\newif\ifelsevierpreprint
\IfFileExists{elsarticle.cls}{\elsevierpreprinttrue}{}

\ifelsevierpreprint
  \documentclass[final,12pt,3p,nopreprintline]{elsarticle}
\else
  \documentclass[11pt]{article}
  \usepackage[margin=1in]{geometry}
\fi

\usepackage{longtable,caption,multirow,array}
\usepackage{amsmath,amssymb,amsthm,amsopn,amsfonts,mathrsfs,amsbsy,amscd}
\usepackage{booktabs,needspace}
\IfFileExists{lmodern.sty}{\usepackage{lmodern}}{}
\ifelsevierpreprint
  \usepackage{microtype}
\fi
\usepackage[colorlinks=true,linkcolor=blue,citecolor=blue,urlcolor=blue]{hyperref}

\theoremstyle{plain}
\newtheorem{theorem}{Theorem}[section]
\newtheorem{proposition}[theorem]{Proposition}
\newtheorem{lemma}[theorem]{Lemma}
\newtheorem{corollary}[theorem]{Corollary}

\newtheorem{example}[theorem]{Example}

\newtheorem{remark}[theorem]{Remark}

\newtheorem{prelimproposition}{Proposition}[subsection]
\newtheorem{prelimlemma}[prelimproposition]{Lemma}
\newtheorem{prelimcorollary}[prelimproposition]{Corollary}
\theoremstyle{definition}
\newtheorem{prelimremark}[prelimproposition]{Remark}
\theoremstyle{plain}
\numberwithin{equation}{section}

\newcommand{\R}{\mathbb R}
\newcommand{\F}{\mathcal F}
\newcommand{\Orb}{\mathcal O}
\newcommand{\G}{\mathfrak g}
\newcommand{\HH}{\mathfrak h}
\newcommand{\ai}{\mathfrak a}
\newcommand{\D}{\mathcal{D}}
\newcommand{\N}{\mathfrak n}
\DeclareMathOperator{\Ad}{Ad}
\DeclareMathOperator{\ad}{ad}
\DeclareMathOperator{\Span}{span}
\DeclareMathOperator{\GL}{GL}
\DeclareMathOperator{\Aut}{Aut}
\DeclareMathOperator{\Lie}{Lie}
\DeclareMathOperator{\Ann}{Ann}
\DeclareMathOperator{\rank}{rank}

\date{}
\ifelsevierpreprint
  
  \ifdefined\elsparagraph
    \let\paragraph\elsparagraph
  \fi
\fi

\begin{document}
\hypersetup{
  pdftitle={Frobeniusian Invariants of Solvable Lie Groups},
  pdfauthor={Abdelhak Abouqateb, Charif Bourzik, Othmane Dani, Mehdi Nabil}
}

\ifelsevierpreprint
  \begin{frontmatter}
\fi
\title{Frobeniusian Invariants of Solvable Lie Groups}

\ifelsevierpreprint
  \author[maist]{Abdelhak Abouqateb}
  \ead{a.abouqateb@uca.ma}
  \author[maist,ispits]{Charif Bourzik}
  \ead{bourzikcharif@gmail.com}
  \author[maist]{Othmane Dani}
  \ead{othmanedani@gmail.com}
  \author[maist]{Mehdi Nabil}
  \ead{mehdi1nabil@gmail.com}

  \address[maist]{MAIST Laboratory, Faculty of Sciences and Technologies,
    Cadi Ayyad University,\\
    B.P. 549 Gueliz, 40000 Marrakesh, Morocco}
  \address[ispits]{Higher Institute of Nursing and Health Techniques,
    Marrakesh, Morocco}
\else
  \author{Abdelhak Abouqateb\({}^{1}\), Charif Bourzik\({}^{1,2}\),\\[2pt] Othmane Dani\({}^{1}\),
  and Mehdi Nabil\({}^{1}\)}
  \maketitle
  \begin{center}
  \small
  \({}^{1}\) MAIST Laboratory, Faculty of Sciences and Technologies,
  Cadi Ayyad University,\\
  B.P. 549 Gueliz, 40000 Marrakesh, Morocco\\
  \({}^{2}\) Higher Institute of Nursing and Health Techniques,
  Marrakesh, Morocco\\[2pt]
  \texttt{a.abouqateb@uca.ma}, \texttt{bourzikcharif@gmail.com}\\
  \texttt{othmanedani@gmail.com}, \texttt{mehdi1nabil@gmail.com}
  \end{center}
\fi

\begin{abstract}
Let \(G\) be a connected solvable Lie group with Lie algebra \(\G\).
We study the closed connected subgroups \(H\) for which \(G/H\)
admits a symplectic form with a \(G\)-invariant primitive.
They are precisely the identity components of coadjoint stabilizers
of covectors on conical orbits. Adjoint weights decide
whether a positive-dimensional quotient exists. For a covector on
an ideal containing \([\G,\G]\), we determine all Frobeniusian
extensions by solving a linear system.
We classify the subgroups up to automorphism for almost abelian groups
and for the group of real upper triangular \(3\times3\) matrices
with positive diagonal entries. The latter has four classes with
quotient dimensions \(0,2,4,4\). For quadratic Lie algebras of
derived length three, passage to the metabelian quotient preserves
the existence of positive-dimensional Frobeniusian quotients
but can lower their maximal dimension.
The Frobeniusian index is the least codimension of a conical
coadjoint orbit. Its difference from the ordinary index attains
every nonnegative even integer among Heintze algebras of derived
length three.
\end{abstract}

\ifelsevierpreprint
  \begin{keyword}
    Solvable Lie groups \sep Frobeniusian homogeneous spaces \sep
    invariant primitives \sep conical coadjoint orbits \sep
    quadratic Lie algebras \sep Frobeniusian index
    \MSC[2020] Primary 17B30. Secondary 53C30, 53D05.
  \end{keyword}
  \end{frontmatter}
\else
  \noindent\textbf{Keywords.} Solvable Lie groups, Frobeniusian homogeneous
  spaces, invariant primitives, conical coadjoint orbits, quadratic Lie
  algebras, Frobeniusian index.

  \smallskip
  \noindent\textbf{2020 Mathematics Subject Classification.}
  Primary 17B30. Secondary 53C30, 53D05.
\fi
\thispagestyle{empty}

\setlength{\topsep}{5pt plus 2pt minus 1pt}
\setlength{\abovedisplayskip}{5pt plus 2pt minus 2pt}
\setlength{\belowdisplayskip}{\abovedisplayskip}
\setlength{\belowdisplayshortskip}{4pt plus 2pt minus 1pt}
\ifelsevierpreprint
  \hypersetup{bookmarksdepth=2}
  \setcounter{tocdepth}{1}
  \begingroup
    \small
    \tableofcontents
  \endgroup
  \clearpage
\else
  \clearpage
  \tableofcontents
\fi

\section{Introduction}

The standard symplectic form on \(\R^{2n}\), \(n\ge1\), is exact
and invariant under translations. Yet it has no translation-invariant
primitive, since every translation-invariant one-form is closed.
This leads to the following question.
Given a connected real Lie group \(G\), for which closed connected
subgroups \(H\) does \(G/H\) admit a \(G\)-invariant one-form
\(\Theta\) with \(d\Theta\) symplectic?

Following~\cite{ABDM}, we call such a one-form \emph{Frobeniusian}
and denote the set of these subgroups by \(\F(G)\).
We include the point \(G/G\). The orbit set \(\F(G)/\Aut(G)\)
classifies the underlying homogeneous spaces up to automorphisms
of the acting group. Keeping track of the primitive leads to a
finer classification, described in Section~\ref{s:aut}.

For \(H=\{e\}\), the question reduces to the classical Frobenius
condition on the Lie algebra \(\G\) of \(G\)~\cite{DiattaManga,Elashvili,Ooms}.
A left-invariant one-form with value \(\alpha\in\G^*\) at the
identity has exterior derivative \(-\omega_\alpha\) there, where
\(\omega_\alpha(X,Y)=\alpha([X,Y])\).
This form is nondegenerate precisely when the coadjoint orbit
of \(\alpha\) is open in \(\G^*\)~\cite[p.~427]{CsikosVerhoczki}.
Whenever open orbits exist, their union is dense
(Proposition~\ref{p:open-orbit}).

For a general quotient, the pullback of a Frobeniusian form to
\(G\) determines a covector \(\alpha\). The radical
\(\G_\alpha=\operatorname{rad}\omega_\alpha\) is then the isotropy
Lie algebra, and \(\alpha\) vanishes on it. Conversely, every
covector with this vanishing property yields a Frobeniusian
quotient. Thus, writing \(G_\alpha\) for the coadjoint stabilizer,
one obtains the correspondence of~\cite{ABDM}
\[
 \F(\G^*)=\{\alpha\in\G^*:\alpha|_{\G_\alpha}=0\},
 \qquad
 \F(G)=\{(G_\alpha)^\circ:\alpha\in\F(\G^*)\}.
\]
The authors of~\cite{ABDM} compute these invariants in low
dimensions and in the nilpotent and semisimple cases. For
nilpotent \(\G\), they obtain \(\F(\G^*)=\{0\}\).
For semisimple \(G\), a coadjoint orbit admits a Frobeniusian
form precisely when the Killing form identifies it with the
adjoint orbit of a nilpotent element.

\paragraph{From open orbits to conical orbits.}
What replaces openness when the isotropy is allowed to vary?
A coadjoint orbit is \emph{conical} if it is invariant under
multiplication by every positive real number.
Theorem~\ref{t:conical} identifies \(\F(\G^*)\) with the union of
the conical orbits. Each Frobeniusian quotient covers the orbit
through the covector determined by its primitive and thus has the
same dimension. Section~\ref{s:almost-dim-three} illustrates why
the choice of covector matters.

\paragraph{Existence and computation for solvable groups.}
By Theorem~\ref{t:weights}, a positive-dimensional Frobeniusian
quotient exists precisely when an adjoint weight takes the value
\(1\). This amounts to solving finitely many real linear systems
on the quotient by the nilradical. The transpose eigenspaces for
all lifts of their solutions recover \(\F(\G^*)\).
For computations, Proposition~\ref{p:extensions} fixes the
restriction to an ideal containing \(\D=[\G,\G]\) and determines
all Frobeniusian extensions and their common orbit dimension.

For a connected almost abelian group, every positive-dimensional
Frobeniusian quotient with connected isotropy is isomorphic to
the orientation-preserving affine group of the line. The actions
of \(G\) can nevertheless be inequivalent.
Theorem~\ref{t:almost-orbits} classifies them by nonzero real
eigenvalues and Jordan block sizes, with a possible identification
of opposite eigenvalues.

For quadratic \(\G\), passage to the quotient by any abelian ideal
preserves the existence of a nonzero Frobeniusian covector
(Theorem~\ref{t:quad-abelian}). In derived length three, existence
can therefore be tested on the metabelian quotient \(\G/\G^{(2)}\).
Theorem~\ref{t:quad-fiber} also recovers the Frobeniusian covectors
that do not descend. In the seven-dimensional example of
Section~\ref{s:quad-seven}, they yield four-dimensional spaces with
nonnormal isotropy, while the metabelian quotient gives spaces of
dimension at most two. Example~\ref{ex:nonquad} shows why the
quadratic hypothesis matters.

\paragraph{The maximal dimension.}
In Section~\ref{s:index} we define the \emph{Frobeniusian index}
and prove that
\[
 \operatorname{ind}_{\F}\G=\min_{\alpha\in\F(\G^*)}\dim\G_\alpha,
 \qquad
 \max_{H\in\F(G)}\dim(G/H)=\dim\G-\operatorname{ind}_{\F}\G .
\]
The difference \(\operatorname{ind}_{\F}\G-\operatorname{ind}\G\)
measures the decrease in maximal orbit dimension when one restricts
to conical orbits. It is always even. Already in dimension three,
algebras of ordinary index \(1\) can have Frobeniusian index \(1\)
or \(3\).

Heintze~\cite{Hei74} proved that every connected homogeneous
Riemannian manifold of strictly negative sectional curvature is
isometric to a simply connected solvable Lie group with a
left-invariant metric. The corresponding \emph{Heintze algebras}
are one-dimensional extensions of nilpotent algebras by derivations
whose eigenvalues have positive real parts.
Example~\ref{ex:heintze-gap} shows that the difference of the two
indices is unbounded even in this class. Varying the derivation
on a fixed sum of \(k\) Engel algebras realizes every even
difference from \(0\) to \(2k-2\), with dimension \(4k+1\),
ordinary index \(2k-1\) and derived length three throughout.

Finally, Section~\ref{s:upper-triangular-quotients} determines
\(\F(G)\) for the group \(T_3^+(\R)\) of real upper triangular
\(3\times3\) matrices with positive diagonal entries.
There are four automorphism classes, with quotient dimensions
\(0,2,4,4\). We give global coordinates and invariant primitives
for each positive-dimensional model. The two four-dimensional
spaces are a product of affine groups and the symplectization of
the Heisenberg group.

\section{Preliminaries and background}\label{s:prelim}

\subsection{Frobeniusian forms and coadjoint stabilizers}\label{s:stabilizer-correspondence}

All Lie algebras are finite-dimensional and real unless otherwise
specified. Lie groups are understood to be second countable.
In this subsection and the next, \(G\) need not be connected.
We assume connectedness from Section~\ref{s:stabilizer-fibers}
onwards and solvability from Section~\ref{s:weights} onwards unless
otherwise indicated. We write \(\D=[\G,\G]\) and denote the
annihilator of a subspace \(V\) by \(\Ann(V)\).

We use \(T^*\) for the transpose of a linear map \(T\). For the
coadjoint action our convention is
\(\Ad_g^*\alpha=\alpha\circ\Ad_{g^{-1}}\).
We equip \(\Orb_\alpha=\Ad^*(G)\alpha\) with the homogeneous
manifold structure of \(G/G_\alpha\). The alternating Kirillov form
\(\omega_\alpha\) and its associated linear map \(b_\alpha:\G\to\G^*\)
satisfy
\[
 b_\alpha(X)(Y)=\omega_\alpha(X,Y)=\alpha([X,Y]),\qquad
 \G_\alpha=\Lie(G_\alpha)=\operatorname{rad}\omega_\alpha=\ker b_\alpha .
\]
We call \(\alpha\) \emph{Frobeniusian} if \(\alpha|_{\G_\alpha}=0\).
A Lie group is \emph{Frobeniusian} if it admits a left-invariant
one-form with symplectic exterior derivative.

\begin{proposition}[Stabilizer correspondence {\cite{ABDM}}]\label{p:correspondence}
Let \(H\) be a closed subgroup of \(G\) with Lie algebra \(\HH\),
and let \(q:G\to G/H\) be the projection.
The map \(\Theta\mapsto(q^*\Theta)_e\) identifies the Frobeniusian
forms on \(G/H\) with the covectors \(\alpha\in\F(\G^*)\) satisfying
\[
 (G_\alpha)^\circ\subseteq H\subseteq G_\alpha .
\]
For such a covector write \(\Theta_\alpha\) for the corresponding
form. Then \(gH\mapsto\Ad_g^*\alpha\) defines an equivariant
covering \(G/H\to\Orb_\alpha\), and
\(\dim(G/H)=\dim\Orb_\alpha=\rank\omega_\alpha\).
If \(H\) is connected, then \(H=H_\alpha:=(G_\alpha)^\circ\).
\end{proposition}

We record the identities that will be used below. For
\(X,Y\in\G\) and \(\bar X=(dq)_eX\), \(\bar Y=(dq)_eY\), one has
\[
 (\Theta_\alpha)_{eH}(\bar X)=\alpha(X),\qquad
 (d\Theta_\alpha)_{eH}(\bar X,\bar Y)=-\omega_\alpha(X,Y).
\]
The second identity follows by differentiating the left-invariant
form \(q^*\Theta_\alpha\). Its radical on \(\G/\HH\) is
\(\G_\alpha/\HH\), which is zero precisely when \(\HH=\G_\alpha\).

\subsection{The spectral criterion and conical coadjoint orbits}\label{s:orbit-criteria}

\begin{proposition}[Spectral criterion]\label{p:eigen}
For each \(\alpha\in\G^*\),
\[
 \alpha\in\F(\G^*)
 \quad\Longleftrightarrow\quad
 \alpha\circ\ad_X=\alpha\ \text{for some }X\in\G .
\]
In particular, a positive-dimensional Frobeniusian quotient exists
if and only if some \(\ad_X\) has a nonzero real eigenvalue.
\end{proposition}

\begin{proof}
Skew symmetry implies that \(b_\alpha(X)\) vanishes on
\(\G_\alpha=\ker b_\alpha\) for every \(X\in\G\).
Both \(\operatorname{im}b_\alpha\) and \(\Ann(\G_\alpha)\) have
dimension \(\dim\G-\dim\G_\alpha\), so they coincide.
The condition \(\alpha|_{\G_\alpha}=0\) therefore means precisely
that \(\alpha=b_\alpha(X)=\alpha\circ\ad_X\) for some \(X\).

If \(\omega_\alpha=0\), then \(\G_\alpha=\G\), so a Frobeniusian
\(\alpha\) must be zero.
Thus Proposition~\ref{p:correspondence} reduces positive dimension
to the existence of a nonzero solution of
\((\ad_X)^*\alpha=\alpha\). Such a solution makes \(1\) an
eigenvalue of \(\ad_X\). Conversely, if \(c\ne0\) is a real
eigenvalue of \(\ad_X\), a nonzero eigenvector of its transpose
for \(c\) solves the normalized equation for \(X/c\).
\end{proof}

We call a coadjoint orbit \(\Orb\) \emph{conical} if
\(r\Orb=\Orb\) for every \(r>0\), including the case \(\Orb=\{0\}\).
For the relation with the restriction of the covector to its
stabilizer, see also~\cite[Section~3.2]{ACHK}.

\Needspace{5\baselineskip}
\begin{theorem}[Conical coadjoint orbits]\label{t:conical}
One has
\[
 \boxed{\ \F(\G^*)=\{\alpha\in\G^*:\Orb_\alpha\text{ is conical}\}.\ }
\]
For each integer \(m\ge1\), \(G\) admits a Frobeniusian homogeneous
space \(G/H\) of dimension \(2m\) if and only if \(\G^*\) contains
a conical coadjoint orbit of dimension \(2m\). The subgroup \(H\)
may be chosen closed and connected.
\end{theorem}

\begin{proof}
The assertion is immediate for \(\alpha=0\).
If \(0\ne\alpha\in\F(\G^*)\), Proposition~\ref{p:eigen} gives
\(X\in\G\) with \(\alpha\circ\ad_X=\alpha\). Exponentiating yields
\[
 \Ad_{\exp(-sX)}^*\alpha=\alpha\circ\exp(s\ad_X)=e^s\alpha .
\]
Thus \(e^s\Ad_g^*\alpha=\Ad_{g\exp(-sX)}^*\alpha\) for all
\(s\in\R\) and \(g\in G\), proving conicality.

Conversely, suppose that \(\alpha\ne0\) and \(\Orb_\alpha\) is
conical. For each \(s\) some element of \(G\) sends \(\alpha\)
to \(e^s\alpha\). To differentiate this relation, we first show
that the dilations can be realized by a single one-parameter
subgroup.

Let \(\Delta=\R_{>0}\alpha\). By linearity, an element of \(G\)
preserves \(\Delta\) precisely when it sends \(\alpha\) into
\(\Delta\). Thus the stabilizer of the ray is
\[
 G_\Delta=\{g\in G:\Ad_g^*\alpha\in\Delta\}.
\]
It is a closed Lie subgroup, since \(\Delta\) is closed in
\(\G^*\setminus\{0\}\) and the orbit map takes values in this
punctured space. Define \(\ell:G_\Delta\to\R\) by
\(\Ad_p^*\alpha=e^{\ell(p)}\alpha\). For \(p,q\in G_\Delta\),
\[
 \Ad_{pq}^*\alpha=\Ad_p^*(e^{\ell(q)}\alpha)
                 =e^{\ell(p)+\ell(q)}\alpha,
\]
so \(\ell\) is an additive character. It is smooth because
\(\ell(p)=\log((\Ad_p^*\alpha)(V))\) for any \(V\) with
\(\alpha(V)=1\), and it is surjective by conicality.

Its differential \((d\ell)_e:\G_\Delta\to\R\), where
\(\G_\Delta=\Lie(G_\Delta)\), is also surjective. Indeed,
differentiating \(\ell\circ L_p=\ell(p)+\ell\) shows that
\(\ell\) has constant rank. If this rank were zero, every point
would be critical and Sard's theorem would imply that
\(\ell(G_\Delta)\) has measure zero, contradicting surjectivity.

Choose \(X\in\G_\Delta\) with \((d\ell)_e(X)=-1\).
The homomorphism \(s\mapsto\ell(\exp(sX))\) is linear with
derivative \(-1\), so \(\Ad_{\exp(sX)}^*\alpha=e^{-s}\alpha\).
Differentiating at zero gives
\(-\alpha\circ\ad_X=-\alpha\), as required by
Proposition~\ref{p:eigen}.

By Proposition~\ref{p:correspondence}, every Frobeniusian
\(G/H\) covers the conical orbit of its defining covector.
Conversely, each conical \(\Orb_\alpha\) gives \(G/(G_\alpha)^\circ\)
of the same dimension, with closed connected isotropy.
\end{proof}

\begin{proposition}[Open coadjoint orbits and density]\label{p:open-orbit}
The orbit \(\Orb_\alpha\) is open in \(\G^*\) if and only if
\(\G_\alpha=\{0\}\). Hence \(G\) is Frobeniusian if and only if
it admits an open coadjoint orbit.

If \(G\) is Frobeniusian, the union of its open coadjoint orbits
is dense in \(\G^*\). If \(G\) is also connected, these orbits
are precisely the connected components of that union.
\end{proposition}

\begin{proof}
For the orbit map \(\Phi_\alpha(g)=\Ad_g^*\alpha\), we have
\((d\Phi_\alpha)_e=-b_\alpha\) and
\(\Phi_\alpha\circ L_g=\Ad_g^*\circ\Phi_\alpha\). Thus
\[
 \rank(d\Phi_\alpha)_g=\rank b_\alpha
   =\dim\G-\dim\G_\alpha\qquad(g\in G).
\]
If \(\G_\alpha=0\), the orbit map is a submersion and its image
is open. Otherwise every point of \(G\) is critical. Sard's
theorem then implies that the image has measure zero in \(\G^*\),
so it cannot be open. The assertion about \(G\) follows by taking
\(H=\{e\}\) in Proposition~\ref{p:correspondence}.

Fix a basis \(e_1,\ldots,e_n\) of \(\G\) and set
\(P(\alpha)=\det(\alpha([e_i,e_j]))_{i,j=1}^n\).
The union of the open orbits is \(U=\{\alpha:P(\alpha)\ne0\}\).
If \(U\ne\varnothing\), then \(P\) is a nonzero polynomial, so
its zero set has empty interior and \(U\) is dense.
Each open orbit is also closed in \(U\), since its complement
there is a union of open orbits. For connected \(G\) each orbit
is connected, which proves the last assertion.
\end{proof}

\subsection{Fibers of the stabilizer map}\label{s:stabilizer-fibers}

From now on \(G\) is connected. By Theorem~\ref{t:conical},
\(\F(G)=\{(G_\alpha)^\circ:\Orb_\alpha\text{ is conical}\}\).
We now fix the isotropy subgroup and determine all invariant
primitives on the corresponding quotient. Since a connected
subgroup is determined by its Lie algebra, it suffices to
prescribe the radical of the Kirillov form.

\begin{prelimproposition}[A prescribed stabilizer]\label{p:prescribed-fiber}
Fix a Lie subalgebra \(\HH\subseteq\G\) and put
\(E_\HH=\Ann(\HH+[\HH,\G])\). The fiber over \(\HH\) of the
map \(\alpha\mapsto\G_\alpha\) on \(\F(\G^*)\) is
\[
 U_\HH=\{\alpha\in E_\HH:\rank \omega_\alpha=\dim\G-\dim\HH\}.
\]
If \(U_\HH\ne\varnothing\), the connected subgroup \(H\) with
Lie algebra \(\HH\) is closed and \(U_\HH\) parametrizes the
Frobeniusian forms on \(G/H\).
\end{prelimproposition}
\begin{proof}
A covector belongs to \(E_\HH\) exactly when it vanishes on
\(\HH\) and \(\HH\subseteq\G_\alpha\). Since
\(\dim\G_\alpha=\dim\G-\rank\omega_\alpha\), the rank condition
turns this inclusion into equality. For any \(\alpha\) in this
fiber, \(H=(G_\alpha)^\circ\) by uniqueness of the connected
subgroup with Lie algebra \(\HH\). The remaining assertions follow
from Proposition~\ref{p:correspondence}.
\end{proof}

\begin{prelimremark}[A determinant test]\label{r:fiber-determinant}
Choose lifts \(X_1,\ldots,X_d\) of a basis of \(\G/\HH\).
For \(\alpha\in E_\HH\) the matrix
\(M_\HH(\alpha)=(\alpha([X_i,X_j]))_{i,j}\) represents the induced
form on \(\G/\HH\), since changing a lift adds brackets killed by
\(\alpha\). Thus \(U_\HH\ne\varnothing\) precisely when
\(\det M_\HH\) is not identically zero as a polynomial on \(E_\HH\).
This excludes odd \(d\). For \(d=0\) the determinant is \(1\)
and \(U_\G=\{0\}\). At the other extreme, \(U_{\{0\}}\) is
the union of the open orbits in Proposition~\ref{p:open-orbit}.
\end{prelimremark}

\begin{prelimproposition}[Primitives with the same exterior derivative]
\label{p:equal-derivatives}
Let \(H\) be the connected subgroup with Lie algebra \(\HH\).
For each \(\alpha\in U_\HH\), the covectors defining the same
symplectic form on \(G/H\) are given by
\[
 \{\beta\in U_\HH:d\Theta_\beta=d\Theta_\alpha\}
 =\alpha+\Ann(\HH+\D).
\]
\end{prelimproposition}
\begin{proof}
By invariance we may compare the derivatives at \(eH\).
Pulling back to \(\G\) gives
\[
 d\Theta_\beta=d\Theta_\alpha
 \ \Longleftrightarrow\ \omega_\beta=\omega_\alpha
 \ \Longleftrightarrow\ (\beta-\alpha)|_\D=0 .
\]
Both covectors already vanish on \(\HH\). Conversely, adding a
functional in \(\Ann(\HH+\D)\) to \(\alpha\) preserves its Kirillov
form and its vanishing on \(\HH\), so the resulting covector still
belongs to \(U_\HH\).
\end{proof}

\begin{prelimproposition}[Pullback from a quotient]\label{l:quotient-pullback}
Let \(J\) be an ideal of \(\G\) and \(q:\G\to\G/J\) the projection.
For every \(\bar\alpha\in(\G/J)^*\), one has
\[
 \G_{q^*\bar\alpha}=q^{-1}((\G/J)_{\bar\alpha}),\qquad
 q(\G_{q^*\bar\alpha})=(\G/J)_{\bar\alpha}.
\]
In particular, \(q^*\bar\alpha\) is Frobeniusian precisely when
\(\bar\alpha\) is, and
\begin{equation}\label{eq:quad-pullback}
 q^*\F((\G/J)^*)=\F(\G^*)\cap\Ann(J).
\end{equation}
\end{prelimproposition}
\begin{proof}
Since \(q\) preserves brackets,
\(\omega_{q^*\bar\alpha}(X,Y)=\omega_{\bar\alpha}(qX,qY)\).
As \(Y\) ranges over \(\G\), \(qY\) ranges over \(\G/J\).
Hence \(X\) lies in the first radical precisely when \(qX\) lies
in the second. This proves both formulas and shows that vanishing
on the radical is equivalent for the two covectors. Finally, every
covector annihilating \(J\) factors uniquely through \(q\).
\end{proof}

\begin{prelimcorollary}[Reduction by the center]\label{c:center-pullback}
For \(J=Z(\G)\), pullback identifies \(\F((\G/J)^*)\) with
\(\F(\G^*)\).
\end{prelimcorollary}
\begin{proof}
Every Kirillov radical contains \(Z(\G)\). Apply~\eqref{eq:quad-pullback}.
\end{proof}

\subsection{Automorphism classes of homogeneous spaces}\label{s:aut}

Two quotients \(G/H\) and \(G/K\) will be called
\emph{equivalent} if there are a diffeomorphism \(f:G/H\to G/K\)
and an automorphism \(\varphi\) of \(G\) such that
\[
 f(g\cdot x)=\varphi(g)\cdot f(x)
 \qquad(g\in G,\ x\in G/H).
\]
At this stage we impose no condition on the primitive.

\begin{prelimproposition}[Equivalence of quotients]\label{p:twisted-equivalence}
For \(H,K\in\F(G)\), the quotients \(G/H\) and \(G/K\) are
equivalent if and only if \(H\) and \(K\) lie in the same
\(\Aut(G)\)-orbit.
\end{prelimproposition}
\begin{proof}
Suppose \(f(eH)=aK\). Since \(f\) is injective,
\[
 g\in H\ \Longleftrightarrow\ f(gH)=f(eH)
 \ \Longleftrightarrow\ \varphi(g)aK=aK .
\]
Thus \(\varphi(H)=aKa^{-1}\). Composing \(f\) with \(L_{a^{-1}}\)
on the target gives the map \(gH\mapsto\psi(g)K\), where
\(\psi=\operatorname{Int}(a^{-1})\circ\varphi\) sends \(H\) onto
\(K\). Conversely, any such \(\psi\) induces this diffeomorphism,
with inverse induced by \(\psi^{-1}\).
\end{proof}

To compute these classes at the Lie algebra level we must determine
which Lie algebra automorphisms integrate to the given group.

\begin{prelimlemma}[Descent from the universal cover]\label{l:aut-descent}
Let \(\pi:\widetilde G\to G\) be the universal covering homomorphism,
\(\Gamma=\ker\pi\), and \(\widetilde A\) the unique integration of
\(A\in\Aut(\G)\) to \(\widetilde G\). Differentiation identifies
\(\Aut(G)\) with
\[
 A_\Gamma=\{A\in\Aut(\G):\widetilde A(\Gamma)=\Gamma\}.
\]
For simply connected \(G\) one has \(A_\Gamma=\Aut(\G)\).
\end{prelimlemma}
\begin{proof}
When \(\widetilde A(\Gamma)=\Gamma\), the rule
\(\pi(u)\mapsto\pi(\widetilde A(u))\) is independent of the lift,
is smooth by local inversion of \(\pi\), and has inverse induced
by \(\widetilde A^{-1}\). Conversely, if \(A=d\varphi_e\) for
\(\varphi\in\Aut(G)\), the homomorphisms
\(\varphi\circ\pi\) and \(\pi\circ\widetilde A\) have the same
differential, hence coincide by connectedness. Taking kernels
gives \(\widetilde A^{-1}(\Gamma)=\Gamma\). Connectedness of \(G\)
also makes differentiation injective.
\end{proof}

\begin{prelimproposition}[Orbits of stabilizers]\label{p:aut-stabilizers}
For \(A\in\Aut(\G)\) write \(A\cdot\alpha=\alpha\circ A^{-1}\).
Then \(A\cdot U_\HH=U_{A\HH}\), and \(H\mapsto\Lie(H)\) induces
\[
 \F(G)/\Aut(G)\simeq\{\G_\alpha:\alpha\in\F(\G^*)\}/A_\Gamma.
\]
\end{prelimproposition}
\begin{proof}
The identity \(\omega_{A\cdot\alpha}(AX,AY)=\omega_\alpha(X,Y)\) gives
\(\G_{A\cdot\alpha}=A\G_\alpha\). Since
\((A\cdot\alpha)(AX)=\alpha(X)\), vanishing on the radical is
preserved in both directions. This proves the assertion on fibers.
Connected subgroups are determined by their Lie algebras, so
Proposition~\ref{p:correspondence} and Lemma~\ref{l:aut-descent}
give the bijection on orbits.
\end{proof}

\begin{prelimproposition}[Retaining the primitive]\label{p:aut-primitives}
If equivalence in Proposition~\ref{p:twisted-equivalence} also
requires \(f^*\Theta_\beta=\Theta_\alpha\), the pairs
\((G/H_\alpha,\Theta_\alpha)\) are classified by
\(\F(\G^*)/A_\Gamma\). Forgetting the primitive gives a surjection
\[
 \F(\G^*)/A_\Gamma\longrightarrow\F(G)/\Aut(G),\qquad
 [\alpha]\longmapsto[H_\alpha].
\]
For a representative \(H\) with Lie algebra \(\HH\), the fiber
over \([H]\) identifies with
\(U_\HH/\{A\in A_\Gamma:A\HH=\HH\}\).
\end{prelimproposition}
\begin{proof}
The base-point adjustment \(f\mapsto L_{a^{-1}}\circ f\) in
Proposition~\ref{p:twisted-equivalence} preserves the primitive
because it is invariant. For the adjusted map induced by \(\psi\),
evaluation at the base point gives
\(\alpha=\beta\circ d\psi_e\), or equivalently
\(\beta=(d\psi_e)\cdot\alpha\). Conversely, if \(\beta=A\cdot\alpha\)
for \(A\in A_\Gamma\), Lemma~\ref{l:aut-descent} integrates \(A\)
to an automorphism \(\psi\) of \(G\).
By Proposition~\ref{p:aut-stabilizers}, it sends \(H_\alpha\)
onto \(H_\beta\). The induced map pulls back \(\Theta_\beta\)
to \(\Theta_\alpha\), since the two invariant forms agree at \(eH_\alpha\). Surjectivity follows from
Proposition~\ref{p:correspondence}. Every class above \([H]\) has
a representative in \(U_\HH\), and Proposition~\ref{p:aut-stabilizers}
shows that two such representatives are equivalent precisely under
an element preserving \(\HH\).
\end{proof}

\section{Adjoint weights and Frobeniusian covectors}\label{s:weights}

\subsection{The adjoint-weight criterion}

For a connected solvable group \(G\), the spectral criterion
reduces the search for a nonzero conical coadjoint orbit to
linear equations. We first explain why these equations are
defined on the quotient by the nilradical.

Let \(\N\) be the nilradical of \(\G\) and let
\(\pi:\G\to\G/\N\) be the projection. By Lie's theorem~\cite{Neeb},
the adjoint representation of the complex solvable algebra
\(\G_{\mathbb C}\) is upper triangular in a single complex basis.
In that basis, denote the diagonal entries of the complexification
of \(\ad_X\) by \(\chi_1(X),\ldots,\chi_m(X)\), where
\(m=\dim_\R\G\). They are the eigenvalues of \(\ad_X\), counted
with multiplicity. Since the basis is independent of \(X\), each
\(\chi_j:\G\to\mathbb C\) is real linear. We call these functionals
the \emph{adjoint weights}.

Every weight vanishes on \(\N\). Indeed, if \(U\in\N\), then
\(\ad_U(\G)\subseteq\N\) and
\(\ad_U(\N^k)\subseteq\N^{k+1}\), where
\(\N^1=\N\) and \(\N^{k+1}=[\N,\N^k]\). Thus
\((\ad_U)^k(\G)\subseteq\N^k=0\) for all sufficiently large \(k\).
The diagonal entries of this nilpotent operator vanish. It follows
that there are real linear forms \(a_j,b_j\) on \(\G/\N\) with
\[
 \chi_j(X)=a_j(\pi X)+i\,b_j(\pi X).
\]
\Needspace{5\baselineskip}
\begin{theorem}[Adjoint-weight criterion]\label{t:weights}
Let \(G\) be a connected solvable Lie group. With the notation
above, set
\[
 S_j=\{\bar X\in\G/\N:a_j(\bar X)=1,\ b_j(\bar X)=0\},
 \qquad \mathcal S=\bigcup_{j=1}^{m}S_j .
\]
The following conditions are equivalent.
\begin{enumerate}
 \item \(G\) admits a positive-dimensional Frobeniusian quotient
 with connected isotropy, equivalently \(\F(\G^*)\ne\{0\}\).
 \item For some \(j\), \(a_j|_{\ker b_j}\ne0\).
 \item At least one of the systems defining \(S_j\) is solvable.
\end{enumerate}
Moreover, the full set of Frobeniusian covectors is
\begin{equation}\label{eq:weight-union}
 \boxed{\displaystyle
 \F(\G^*)=\{0\}\cup
 \bigcup_{X\in\pi^{-1}(\mathcal S)}
 \ker\bigl((\ad_X)^*-I_{\G^*}\bigr).}
\end{equation}
Each eigenspace occurring in the union is nonzero.
\end{theorem}

\begin{proof}
By Proposition~\ref{p:eigen}, condition~\textup{(1)} holds exactly
when some \(\ad_X\) has a nonzero real eigenvalue. The eigenvalues
are the numbers \(a_j(\pi(X))+i\,b_j(\pi(X))\). Since \(\pi\)
is surjective, one of these numbers is real and nonzero for some
\(X\) precisely when~\textup{(2)} holds. If \(\bar X\in\ker b_j\)
and \(a_j(\bar X)\ne0\), dividing \(\bar X\) by \(a_j(\bar X)\)
gives a point of \(S_j\). Conversely, every point of \(S_j\)
satisfies~\textup{(2)}.

If \(\pi(X)\in\mathcal S\), then \(1\) is an eigenvalue of
\(\ad_X\) and hence of its real transpose. Every covector in the
resulting eigenspace satisfies \(\alpha\circ\ad_X=\alpha\), so
it is Frobeniusian. Conversely, for each nonzero Frobeniusian
\(\alpha\), Proposition~\ref{p:eigen} provides an \(X\) satisfying
this equation. Then \(\chi_j(X)=1\) for some \(j\), so
\(\pi(X)\in S_j\). This proves~\eqref{eq:weight-union}.
\end{proof}

If \(b_j=0\), the system for that weight is solvable precisely
when \(a_j\ne0\). If \(b_j\ne0\), it is solvable precisely when
\(a_j\) and \(b_j\) are linearly independent, since
\(\Ann(\ker b_j)=\R b_j\). Thus existence needs only finitely
many tests. In contrast, the union in~\eqref{eq:weight-union}
must include \emph{all} lifts of the solutions. The eigenvalues
are independent of the lift, but the eigenspaces can vary, as
we will see in Proposition~\ref{p:almost}.

\begin{remark}[Completely solvable cases]
For nilpotent \(\G\) every \(\ad_X\) is nilpotent, so
\(\F(\G^*)=\{0\}\) and the only Frobeniusian quotient with connected isotropy
is the point. Conversely, suppose \(\G\) is completely solvable,
that is, every \(\ad_X\) has real spectrum. If no positive-dimensional
Frobeniusian quotient exists, every adjoint eigenvalue is zero.
All adjoint maps are then nilpotent, and Engel's theorem implies
that \(\G\) is nilpotent.
\end{remark}

\begin{example}[A reductive quotient with nontrivial isotropy]\label{ex:reductive}
Let \(G\) be the group of real upper triangular \(3\times3\) matrices
with positive diagonal entries and determinant \(1\). Its Lie
algebra \(\G\) has basis \(T,S,X,Y,Z\), where
\[
T=\operatorname{diag}(1,0,-1),\quad
S=\tfrac13\operatorname{diag}(1,-2,1),\quad
X=E_{12},\quad Y=E_{23},\quad Z=E_{13}.
\]
The nonzero brackets, up to skew symmetry, are
\[
[T,X]=X,\;\; [T,Y]=Y, \;\; [T,Z]=2Z,\;\;\;
[S,X]=X, \;\; [S,Y]=-Y, \;\; [X,Y]=Z.
\]

Here \(\D=\Span\{X,Y,Z\}\), \([\D,\D]=\R Z\), and the next
derived ideal is zero. Thus \(\G\) has derived length three. The Heisenberg ideal \(\D\) is the nilradical.
Indeed, \(\ad_{aT+bS+w}|_{\D}\), \(w\in\D\), has diagonal entries
\(a+b,a-b,2a\) in a triangular basis. If \((a,b)\ne(0,0)\),
this operator is not nilpotent, excluding \(aT+bS+w\) from
\(\N\). Also \(\operatorname{tr}(\ad_T)=4\), so \(G\) is nonunimodular.

The weight \(2a\) takes the value \(1\) at \(T/2\), and
\(\alpha=Z^*\) satisfies \((\ad_{T/2})^*\alpha=\alpha\).
The only nonzero Kirillov pairings up to skew symmetry are
\(\omega_\alpha(T,Z)=2\) and \(\omega_\alpha(X,Y)=1\). Thus
\[
 \G_\alpha=\R S,\qquad
 H_\alpha=\{\operatorname{diag}(r,r^{-2},r):r>0\}.
\]
The complement \(\Span\{T,X,Y,Z\}\) of \(\G_\alpha\) is
\(\ad_S\)-invariant and hence \(\Ad(H_\alpha)\)-invariant.
Thus the four-dimensional quotient is reductive. The subgroup
\(H_\alpha\) is not normal, since \([S,X]=X\notin\R S\).
The action is effective. Indeed, any element of its kernel lies
in \(H_\alpha\), and \(\exp(sS)\) acts on the tangent directions
\(X,Y\) by \(e^s,e^{-s}\), respectively. We give global coordinates
in Section~\ref{s:upper-triangular-quotients}.
\end{example}

\Needspace{5\baselineskip}
\subsection{Covectors with a prescribed restriction}\label{s:restriction}

Theorem~\ref{t:weights} describes \(\F(\G^*)\) as a union of
eigenspaces. For computations it is often simpler to fix the
restriction of the covector to an ideal \(W\supseteq\D\).
The following argument applies to any Lie algebra. We will use it
with an abelian ideal of codimension one in Section~\ref{s:almost}
and with \(W=\D\) in Section~\ref{s:quad-three}.

Let \(\pi:\G\to\ai=\G/W\) be the projection. Since all brackets
belong to \(W\), every extension of \(\lambda\in W^*\) has the
same Kirillov form and the same stabilizer Lie algebra, given by
\[
 \omega^\lambda(X,Y)=\lambda([X,Y]),\qquad
 K_\lambda=\operatorname{rad}\omega^\lambda .
\]
To test whether an extension is Frobeniusian, consider the map
\[
 S_\lambda:\G\to W^*,\qquad S_\lambda(X)(w)=\lambda([X,w]).
\]

\begin{proposition}[Extension and rank]\label{p:extensions}
Let \(W\) be an ideal containing \([\G,\G]\). A covector
\(\lambda\in W^*\) admits a Frobeniusian extension to \(\G\) if
and only if the linear system \(S_\lambda(X_0)=\lambda\) is
solvable. For any solution, put \(\alpha_0=\lambda\circ\ad_{X_0}\)
and \(L_\lambda=\pi(\ker S_\lambda)\). Then
\begin{align}
 \{\alpha\in\F(\G^*):\alpha|_W=\lambda\}
   &=\alpha_0+\pi^*\Ann(L_\lambda),\label{eq:extensions}\\
 \rank \omega^\lambda
   &=2\rank S_\lambda-\rank(S_\lambda|_W).\label{eq:extension-rank}
\end{align}
\end{proposition}

\begin{proof}
Let \(\alpha\) be a Frobeniusian extension of \(\lambda\).
By Proposition~\ref{p:eigen}, there is an \(X_0\in\G\) such that
\(\alpha\circ\ad_{X_0}=\alpha\). Restricting this equation to
\(W\) gives \(S_\lambda(X_0)=\lambda\).
Conversely, any solution makes \(\alpha_0\) an extension.
Since \([X_0,\G]\subseteq W\), we obtain
\(\alpha_0\circ\ad_{X_0}=\lambda\circ\ad_{X_0}=\alpha_0\).

We claim \(\pi(K_\lambda)=L_\lambda\). The inclusion from left
to right follows from \(K_\lambda\subseteq\ker S_\lambda\).
For \(Y\in\ker S_\lambda\) and \(Z\in\G\), Jacobi gives
\[
 \lambda([[Y,X_0],Z])
 =\lambda([Y,[X_0,Z]])-\lambda([X_0,[Y,Z]])
 =-\lambda([Y,Z]).
\]
Indeed the first term vanishes, and \(S_\lambda(X_0)=\lambda\)
applies to \([Y,Z]\in W\). Thus \(Y+[Y,X_0]\in K_\lambda\)
projects to \(\pi Y\), proving the claim.

Every extension has the form \(\alpha_0+\xi\), with
\(\xi\in\Ann(W)\). Since \(\alpha_0\) vanishes on \(K_\lambda\),
the extension is Frobeniusian precisely when \(\xi\) also
vanishes there. Thus the fiber is
\[
 \alpha_0+\Ann(W+K_\lambda)
   =\alpha_0+\pi^*\Ann(\pi K_\lambda)
   =\alpha_0+\pi^*\Ann(L_\lambda).
\]

Finally, \(S_\lambda^*(w)(X)=\omega^\lambda(X,w)\) for \(w\in W\),
so \(\ker S_\lambda^*=K_\lambda\cap W\).
Since \(K_\lambda\) and \(\ker S_\lambda\) have the same projection,
\[
 \dim\ker S_\lambda-\dim K_\lambda
 =\dim\ker(S_\lambda|_W)-\dim\ker S_\lambda^*
 =\rank S_\lambda-\rank(S_\lambda|_W).
\]
Subtracting nullities gives~\eqref{eq:extension-rank}.
For \(\lambda=0\) one has \(K_\lambda=\G\), so the only
Frobeniusian extension is zero.
\end{proof}

\paragraph{The metabelian case.}
When \(\D\) is abelian, we call \(\G\) \emph{metabelian}.
Choose any abelian ideal \(W\supseteq\D\), for instance \(W=\D\).
Then \(S_\lambda\) factors through \(\ai\) as
\[
 T_\lambda(a)=\lambda\circ\rho(a),\qquad
 \rho(\pi X)w=[X,w].
\]
Thus the extension condition is \(T_\lambda(a_0)=\lambda\), and
\eqref{eq:extension-rank} gives \(2\rank T_\lambda\) for the quotient
dimension since \(S_\lambda|_W=0\). Neither formula requires a
splitting. For a solution \(a_0\) in the split case \(\G=\ai\ltimes W\),
\(\alpha_0=(0,\lambda)\) for the lift \((a_0,0)\). Hence the allowed
covectors are \((p,\lambda)\) with \(p\in\Ann(\ker T_\lambda)\),
and pairing separately with \(W\) and \(\ai\) gives
\(\G_\alpha=\ker T_\lambda\oplus\ker T_\lambda^*\) as a vector
space. If the action has a common real eigenbasis \((w_i)\)
with weights \(\chi_i\), the condition on \(\lambda\) becomes
\[
 \chi_i(a_0)=1\qquad\text{for every \(i\) with \(\lambda(w_i)\ne0\)} .
\]
All the active weights must therefore take the value \(1\) at
the same point \(a_0\).

\Needspace{5\baselineskip}
\begin{example}[Dilations and rotations of the plane]\label{ex:complex}
Let \(\G=\ai\ltimes_\rho W\), where \(\ai=\R A\oplus\R B\)
and \(W=\R e_1\oplus\R e_2\) are abelian. The action is given by
\[
 \rho(sA+tB)=sI+tJ,\qquad
 J=\begin{pmatrix}0&-1\\1&0\end{pmatrix}.
\]
Thus \(A\) generates dilations and \(B\) generates rotations.
The identity \([A,w]=w\) gives \(\D=W\), so \(\G\) is
metabelian. Moreover, \(sI+tJ\) is invertible for
\((s,t)\ne(0,0)\). Hence no element outside \(W\) acts
nilpotently on \(W\), and \(W=\N\).
Since \(J^2=-I\), the nonzero adjoint weights are \(s\pm it\).
Both take the value \(1\) at \(A\), so Theorem~\ref{t:weights}
guarantees a positive-dimensional quotient.

To determine all covectors, write \(\alpha=(p,\lambda)\) with
\(p\in\ai^*\) and \(\lambda=x e_1^*+y e_2^*\).
For every \(\lambda\), the equation \(T_\lambda(a_0)=\lambda\)
has the solution \(a_0=A\). Moreover,
\[
 T_\lambda(sA+tB)=(sx+ty)e_1^*+(sy-tx)e_2^*,\qquad
 [T_\lambda]=\begin{pmatrix}x&y\\y&-x\end{pmatrix}.
\]
For \(\lambda\ne0\) the determinant is \(-(x^2+y^2)\ne0\).
Thus \(p\) is arbitrary and \(\rank\omega_\alpha=2\rank T_\lambda=4\),
so \(\G_\alpha=0\). For \(\lambda=0\) only the zero extension
is Frobeniusian. Hence
\[
 \F(\G^*)=\{0\}\cup\bigl(\ai^*\times(W^*\setminus\{0\})\bigr),
 \qquad \F(G)=\{G,\{e\}\}.
\]
Since \(\dim W=2\), the nonzero locus is connected and thus
a single dense open orbit by Proposition~\ref{p:open-orbit}.
\end{example}

\Needspace{5\baselineskip}
\begin{example}[Products of affine groups]\label{ex:product}
Let \(L=\operatorname{Aff}^+(\R)\) be the group of transformations
\(u\mapsto au+b\) with \(a>0\), and let \(G=L^m\), \(m\ge1\).
In the \(i\)-th factor choose generators \(t_i,x_i\) of dilations
and translations, respectively. Then \([t_i,x_i]=x_i\), and
brackets between distinct factors vanish. Write
\[
 \alpha=\sum_{i=1}^m(p_i t_i^*+q_i x_i^*),\qquad
 S=\{i:q_i\ne0\}.
\]
In the ordered basis \(t_1,x_1,\ldots,t_m,x_m\), the Kirillov
matrix is block diagonal. Its \(i\)-th block is
\(\left(\begin{smallmatrix}0&q_i\\-q_i&0\end{smallmatrix}\right)\).
This block has rank two if \(i\in S\) and vanishes otherwise. Hence
\[
 \G_\alpha=\bigoplus_{i\notin S}\Span\{t_i,x_i\},
 \qquad \rank \omega_\alpha=2|S|.
\]
In particular the determinant is \(\prod_i q_i^2\).
The nonvanishing locus has \(2^m\) connected components, one for
each choice of signs of \(q_1,\ldots,q_m\). These components are
exactly the open coadjoint orbits by Proposition~\ref{p:open-orbit}.
Their union is dense, although no individual orbit is dense.

On each summand of the radical, \(\alpha(x_i)=q_i=0\) already.
Vanishing on the radical therefore requires exactly \(p_i=0\)
for \(i\notin S\). In other words,
\[
 \F(\G^*)=\{\alpha\in\G^*:q_i=0\ \Longrightarrow\ p_i=0
                         \text{ for every }i\}.
\]
The connected isotropy subgroup is the kernel of the projection
onto the factors indexed by \(S\). Explicitly,
\[
 H_S=\{(g_1,\ldots,g_m)\in L^m:g_i=e\text{ for }i\in S\},
 \qquad G/H_S\simeq L^{|S|}.
\]
Taking \(\alpha=\sum_{i\in S}x_i^*\) realizes every subset \(S\).
Thus \(\F(G)=\{H_S:S\subseteq\{1,\ldots,m\}\}\) has \(2^m\)
members, with \(H_\varnothing=G\) and \(H_{\{1,\ldots,m\}}=\{e\}\).

Permutations of the factors carry \(H_S\) to \(H_{S'}\) whenever
\(|S|=|S'|\). Conversely, an automorphism preserves the quotient
dimension \(2|S|\). Hence \([H_S]\mapsto |S|\) gives a bijection
\[
 \F(G)/\Aut(G)\ \longrightarrow\ \{0,1,\ldots,m\}.
\]
For \(m=2\), interchanging the factors identifies the two
proper nontrivial subgroups, giving three classes in all.
\end{example}

\Needspace{5\baselineskip}
\section{Almost abelian groups and their automorphism classes}\label{s:almost}

A connected Lie group \(G\) is \emph{almost abelian} if its Lie
algebra \(\G\) is nonabelian and admits an abelian ideal \(W\)
of codimension one. Equivalently, \(G\) is nonabelian and has a
connected abelian normal Lie subgroup of codimension one. Indeed,
the connected subgroup integrating \(W\) is normal because \(G\)
is connected and \(W\) is an ideal. Its closure is abelian, so it
cannot be all of \(G\). By codimension one the subgroup and its
closure have the same Lie algebra and hence coincide.
For the structure and automorphisms of almost abelian algebras
see~\cite{Gorbatsevich,Avetisyan}. For the corresponding groups
and their discrete central quotients see~\cite{AlmostGroups}.

Choose \(t\in\G\setminus W\) and put \(D=\ad_t|_W\). Then
\[
 \G=\R t\ltimes_D W,\qquad [a t+u,b t+v]=aDv-bDu .
\]
Since \(D\ne0\) and \(\D=D(W)\subseteq W\), the algebra \(\G\)
is metabelian. The splitting \(\G=\R t\oplus W\) integrates to
the simply connected group
\[
 \widetilde G_D=\R\ltimes W,\qquad
 (r,u)(s,v)=(r+s,u+e^{rD}v).
\]
Write \(\pi:\widetilde G_D\to G\) for the covering homomorphism and
\(\Gamma=\ker\pi\), a discrete central subgroup.

\subsection{From adjoint weights to all Frobeniusian covectors}

After \(\G\), the lower central series is \(D(W),D^2(W),\ldots\).
If \(D\) is nilpotent, so is \(\G\), and only the point occurs.
Otherwise \(W\) is the nilradical by codimension one and is
therefore characteristic. Identify \(\G/\N\) with \(\R\) by
\(a t+W\mapsto a\). The nonzero adjoint weights are
\(\chi_\mu(a)=a\mu\), where \(\mu\) ranges over the nonzero
complex eigenvalues of \(D\). The system of Theorem~\ref{t:weights}
becomes
\[
 a\,\operatorname{Re}\mu=1,\qquad a\,\operatorname{Im}\mu=0.
\]
This requires \(\mu\) to be real and nonzero. To recover the
covectors, we must also vary the lift \(at+u\).

Write \(t^*(t)=1\), \(t^*|_W=0\), and extend \(W^*\) by zero on
\(t\). Let \(\Sigma\) be the set of nonzero real eigenvalues of
\(D\), and put \(E_c=\ker(D^*-cI)\subset W^*\) for \(c\in\Sigma\).

\begin{proposition}[Covectors and stabilizers]\label{p:almost}
For every almost abelian Lie algebra,
\[
 \F(\G^*)=\{0\}\ \cup\
 \bigcup_{c\in\Sigma}
 \{s t^*+\lambda:s\in\R,\ \lambda\in E_c\setminus\{0\}\}.
\]
For each nonzero covector in this union,
\(\G_\alpha=\ker\lambda\subseteq W\). In particular, a
positive-dimensional Frobeniusian quotient exists if and only if
\(\Sigma\ne\varnothing\), and every such quotient has dimension two.
\end{proposition}

\begin{proof}
For \(\alpha=s t^*+\lambda\) and \(X=a t+u\), evaluation on
\(W\) and on \(t\), respectively, gives
\[
 \alpha\circ\ad_X=\alpha
 \quad\Longleftrightarrow\quad
 aD^*\lambda=\lambda,\qquad -\lambda(Du)=s .
\]
The first equation is the restriction condition of
Proposition~\ref{p:extensions}, with \(T_\lambda(a)=aD^*\lambda\).
If \(\lambda=0\), the second equation
forces \(s=0\). Otherwise the first requires \(a=1/c\) and
\(\lambda\in E_c\) for some \(c\in\Sigma\). The second becomes
\(-c\lambda(u)=s\), which has a solution for every \(s\in\R\).
Keeping only the lift \(t/c\) would force \(s=0\), which
explains the need for all lifts in Theorem~\ref{t:weights}.
For a nonzero solution,
\[
 \omega_\alpha(r t+w,b t+v)=c\bigl(r\lambda(v)-b\lambda(w)\bigr).
\]
This vanishes for every \(b,v\) exactly when \(r=0\) and
\(\lambda(w)=0\), as claimed.
\end{proof}

\subsection{Connected isotropy and the geometry of the quotients}

By Proposition~\ref{p:almost}, the stabilizer Lie algebra of a nonzero
Frobeniusian covector \(s t^*+\lambda\) is determined by
\(\ker\lambda\). Two nonzero linear forms on \(W\) have the
same kernel precisely when they are proportional.
We therefore write \([\lambda]=\R\lambda\) and denote the set of
lines in \(E_c\) by \(\mathbb P(E_c)\).

\begin{corollary}[The group invariant]\label{c:almost-group}
For \([\lambda]\in\mathbb P(E_c)\), put
\(H_{[\lambda]}=\pi(\{0\}\times\ker\lambda)\). Then
\[
 \F(G)=\{G\}\ \sqcup\
 \bigsqcup_{c\in\Sigma}\{H_{[\lambda]}:[\lambda]\in\mathbb P(E_c)\}.
\]
Every proper member is normal, and \(G/H_{[\lambda]}\) is
isomorphic as a Lie group to the orientation-preserving affine
group \(\operatorname{Aff}^+(\R)\).
\end{corollary}

\begin{proof}
If \(\Sigma=\varnothing\), Proposition~\ref{p:almost} gives
\(\F(G)=\{G\}\). Otherwise, fix \(c\in\Sigma\). Commuting
with all \((0,v)\) and all \((s,0)\) shows that \((r,u)\) is central
in \(\widetilde G_D\) precisely when \(e^{rD}=I\) and \(Du=0\).
The first condition implies \(e^{rc}=1\), hence \(r=0\). Therefore
\begin{equation}\label{eq:almost-deck}
 \Gamma\subseteq\{0\}\times\ker D.
\end{equation}
For \(0\ne\lambda\in E_c\), the identity
\(\lambda(e^{rD}v)=e^{cr}\lambda(v)\) shows that
\[
 (r,u)\longmapsto\bigl(x\longmapsto e^{cr}x+\lambda(u)\bigr)
\]
is a surjective homomorphism to \(\operatorname{Aff}^+(\R)\).
Its kernel \(\{0\}\times\ker\lambda\) contains \(\Gamma\), since
\(c\lambda=\lambda\circ D\) vanishes on \(\ker D\). It descends
to \(G\) with connected kernel \(H_{[\lambda]}\).
The kernel in \(G\) has Lie algebra \(\ker\lambda\), so it is the
connected isotropy subgroup in Proposition~\ref{p:almost}.
Conversely, every proper isotropy arises in this way. The Lie
algebra \(\ker\lambda\) determines the line \([\lambda]\), which
in turn determines \(c\). This proves the disjoint union formula.
\end{proof}

In the coordinates \(x\mapsto A x+B\), \(A>0\), on the affine
group, the primitive associated with \(s t^*+\lambda\) is
\[
 \Theta=\frac{s}{c}\frac{dA}{A}+\frac{dB}{A},
 \qquad d\Theta=-\frac{dA\wedge dB}{A^2}.
\]
Indeed, the two one-forms \(dA/A\) and \(dB/A\) are left invariant,
and their pullbacks at the identity are \(c t^*\) and \(\lambda\).
Varying \(s\) leaves the exterior derivative unchanged, as in
Proposition~\ref{p:equal-derivatives}. Although the quotient groups
are all isomorphic, their \(G\)-actions can be inequivalent.

\subsection{Automorphism classes and Jordan block sizes}

Assume \(\Sigma\ne\varnothing\). For \(c\in\Sigma\), let
\(\mathcal{B}_c\) be the set of distinct sizes of Jordan blocks of
\(D\) at \(c\). For \(0\ne\lambda\in E_c\) define
\[
 j_c(\lambda)=\max\{j\ge0:\lambda\in\operatorname{im}(D^*-cI)^j\}.
\]
The number \(j_c(\lambda)\) depends only on the line \([\lambda]\).
The following lemma explains how to read it from a Jordan basis.

\begin{lemma}[Orbits of eigenlines]\label{l:chains}
Two lines in \(\mathbb P(E_c)\) are related by an invertible map
commuting with \(D^*\) if and only if they have the same value
of \(j_c\). The possible values are \(k-1\) with \(k\in\mathcal{B}_c\).
The map may be chosen to act as the identity on every other
primary component of \(D^*\).
\end{lemma}

\begin{proof}
Put \(N_c=D^*-cI\) and \(m=\dim W\). In the decomposition
\[
 W^*=\ker N_c^m\oplus\operatorname{im}N_c^m
\]
the first summand contains \(E_c\) and \(N_c\) is invertible on
the second. Thus it suffices to work in the first summand.
There choose Jordan chains
\(v_1,\ldots,v_k\) with \((D^*-cI)v_i=v_{i-1}\) and \(v_0=0\).
The eigenvectors \(v_1\), one from each chain, form a basis of
\(E_c\). Such a vector lies in the image of the \(j\)-th power
precisely when its chain has length at least \(j+1\). Thus
\(j_c(\lambda)+1\) is the shortest length \(k\) occurring with
nonzero coefficient in \(\lambda\). Commuting automorphisms
preserve all the images in the definition of \(j_c\).

Conversely, let \(k=j_c(\lambda)+1\) and fix any chain
\(v_1,\ldots,v_k\) of length \(k\). An invertible change among
all chains of that length sends their contribution to \(v_1\).
Applying the same change at each level of the chains ensures that
the resulting map commutes with \(N_c\). For a longer chain \(w_1,\ldots,w_\ell\), let \(U\)
send \(v_i\) to \(w_i\) for \(1\le i\le k\) and vanish on the
remaining chains. Then \(U\) commutes with \(D^*\) on this component
and \(U^2=0\). Applying \(I-bU\) removes the term \(b w_1\)
from \(\lambda\). Repeating this operation gives a single chosen
eigenvector from a chain of length \(k\). The chosen chain can
be fixed in advance, and the changes extend by the identity on
the complementary primary components.
\end{proof}

\Needspace{5\baselineskip}
\begin{theorem}[Automorphism classes for almost abelian groups]\label{t:almost-orbits}
Let \(G\) be a connected almost abelian group. Besides the point
class \([G]\), the elements of \(\F(G)/\Aut(G)\) are parametrized by
\[
 \{(c,k):c\in\Sigma,\ k\in\mathcal{B}_c\}/\!\sim .
\]
If \(D\) is similar over \(\R\) to \(-D\), the relation
identifies \((c,k)\) with \((-c,k)\). Otherwise it is equality.
The subgroup \(H_{[\lambda]}\) corresponds to
\((c,j_c(\lambda)+1)\) for \(\lambda\in E_c\setminus\{0\}\).
\end{theorem}

\begin{proof}
If \(\Sigma=\varnothing\), Corollary~\ref{c:almost-group} gives the
claim. Otherwise \(W=\N\) is characteristic. We first find the
possible identifications at the Lie algebra level and then verify
that each is realized on \(G\).

\emph{Necessity.}
An automorphism of \(\G\) has the form
\[
 t\longmapsto a t+w_0,\qquad w\longmapsto Pw,\qquad
 a\in\R^\times,\quad P\in\GL(W),\quad PD=aDP .
\]
Indeed the last equality expresses preservation of \([t,w]=Dw\).
Since the finite spectrum of \(D\) contains a nonzero element
and is invariant under multiplication by \(a\), we have \(|a|=1\).
The map \(Q=(P^{-1})^*\) sends the line defining \(\ker\lambda\)
to the line defining \(P(\ker\lambda)\). From \(QD^*=aD^*Q\)
we obtain
\[
 Q(D^*-cI)^j=a^j(D^*-(c/a)I)^j Q .
\]
Thus the eigenvalue becomes \(c/a\) and \(j_c\) is preserved in
the sense that \(j_{c/a}(Q\lambda)=j_c(\lambda)\).
The case \(a=-1\) requires \(PDP^{-1}=-D\), a condition on the
whole operator, including its nonreal spectrum.

\emph{Realization on \(G\).}
By \eqref{eq:almost-deck} and Lemma~\ref{l:aut-descent}, it suffices
to realize the required maps by automorphisms of \(\widetilde G_D\)
fixing \(\{0\}\times\ker D\) pointwise. For \(a=1\), choose \(Q\)
as in Lemma~\ref{l:chains} and set \(P=(Q^{-1})^*\) under the
natural identification \(W^{**}=W\). Then \(P\) commutes with
\(D\). Moreover \(Q^{-1}\lambda-\lambda\) belongs to the generalized
\(c\)-eigenspace of \(D^*\) for every \(\lambda\in W^*\).
Every element of that eigenspace vanishes on \(\ker D\), since
\(c\ne0\). Thus \(\lambda(Pw)=\lambda(w)\) for \(w\in\ker D\)
and all \(\lambda\), so \(P\) fixes \(\ker D\) pointwise.

If \(D\) is similar to \(-D\), choose an invertible \(P\) with
\(PD=-DP\). It preserves both summands of
\(W=\ker D^m\oplus\operatorname{im}D^m\), \(m=\dim W\).
Keep \(P\) on \(\operatorname{im}D^m\). On each Jordan chain
\(De_i=e_{i-1}\), \(e_0=0\), of \(\ker D^m\), redefine
\(Pe_i=(-1)^{i-1}e_i\). The resulting map still anticommutes
with \(D\) and fixes \(\ker D\) pointwise.

In both cases \((r,u)\mapsto(ar,Pu)\) is a group automorphism
because \(Pe^{rD}=e^{arD}P\). It descends to \(G\). Composing a
sign change, when available, with the commuting maps above realizes
every stated identification. Proposition~\ref{p:aut-stabilizers}
now gives the classification.
\end{proof}

In particular, the orbit set is finite, even when \(\F(G)\)
contains a positive-dimensional family of subgroups. If
\(b=\sum_{c\in\Sigma}|\mathcal{B}_c|\), then
\[
 \bigl|\F(G)/\Aut(G)\bigr|=
 \begin{cases}
  1+b/2,&\text{if \(D\) is similar to \(-D\)},\\
  1+b,&\text{otherwise}.
 \end{cases}
\]
Indeed the sign change, when available, pairs distinct nonzero
eigenvalues with identical block sizes.

\begin{example}[Two classes at one eigenvalue]
Take \(D=J_2(1)\oplus(1)\) on \(W=\R^3\), where
\(J_2(1)=\left(\begin{smallmatrix}1&1\\0&1\end{smallmatrix}\right)\).
Then \(E_1=\Span\{e_2^*,e_3^*\}\), whereas
\(\operatorname{im}(D^*-I)=\R e_2^*\). For
\(0\ne\lambda=b e_2^*+d e_3^*\), we have \(j_1(\lambda)=1\)
if \(d=0\) and \(j_1(\lambda)=0\) otherwise. The two proper classes
have representatives with isotropy algebras
\(\Span\{e_1,e_3\}\) and \(\Span\{e_1,e_2\}\). Both quotients are
affine groups, but Theorem~\ref{t:almost-orbits} distinguishes
their actions. Including the point gives three classes.
\end{example}

\Needspace{5\baselineskip}
\begin{example}[A nontrivial covering kernel]
Let \(W\) have basis \(x,y,z_1,z_2\), with
\[
 Dx=x,\qquad Dy=-y,\qquad Dz_1=0,\qquad Dz_2=z_1.
\]
Take \(G=\widetilde G_D/\Gamma\), where
\(\Gamma=\{(0,nz_1):n\in\mathbb Z\}\). The weights \(a\) and
\(-a\) give the proper isotropy subgroups \(H_{[x^*]}\) and
\(H_{[y^*]}\). To exchange them, let \(P\) interchange \(x,y\),
fix \(z_1\) and send \(z_2\) to \(-z_2\). Then \(PD=-DP\),
and \((r,u)\mapsto(-r,Pu)\) fixes \(\Gamma\) pointwise. Hence it
induces an automorphism of \(G\) exchanging the two subgroups.
There is one proper class, even though \(G\) is not simply connected.
\end{example}

\Needspace{5\baselineskip}
\subsection{Three-dimensional examples}\label{s:almost-dim-three}

Take \(W=\Span\{e_1,e_2\}\) and
\(J=\left(\begin{smallmatrix}0&-1\\1&0\end{smallmatrix}\right)\).
Up to real Jordan form and rescaling \(t\), Proposition~\ref{p:almost}
and Theorem~\ref{t:almost-orbits} give the following table.
In every nonzero family \(s t^*+\lambda\), \(s\) is arbitrary.
The last column includes the point.
\begin{center}
\small
\renewcommand{\arraystretch}{1.22}
\begin{tabular}{@{}llll@{}}
\toprule
\(D\)&Nonzero \(\lambda\)&Proper isotropy algebras&Classes\\
\midrule
Nonzero nilpotent&None&None&\(1\)\\
\(\operatorname{diag}(1,0)\)&\(\R^\times e_1^*\)&\(\R e_2\)&\(2\)\\
\(J_2(1)\)&\(\R^\times e_2^*\)&\(\R e_1\)&\(2\)\\
\(I\)&\(W^*\setminus\{0\}\)&All lines in \(W\)&\(2\)\\
\(\operatorname{diag}(1,-1)\)&\(\R^\times e_1^*\cup\R^\times e_2^*\)&
\(\R e_1,\R e_2\)&\(2\)\\
\(\operatorname{diag}(1,c)\), \(c\ne0,\pm1\)&
\(\R^\times e_1^*\cup\R^\times e_2^*\)&\(\R e_1,\R e_2\)&\(3\)\\
\(cI+J\), \(c\in\R\)&None&None&\(1\)\\
\bottomrule
\end{tabular}
\end{center}
For \(D=I\) all lines are equivalent. For distinct nonzero
eigenvalues \(1,c\), the two eigenlines can be exchanged exactly
when \(c=-1\), giving a unimodular example. For \(cI+J\) the
weights \(a(c\pm i)\) are real only when \(a=0\).

To compare with the low-dimensional calculations in~\cite{ABDM},
note that the convention \([w,e_3]=Dw\) corresponds to \(t=-e_3\). For \(\mathfrak{aff}(1,\R)\oplus\R\), use instead
the basis \([e_1,e_2]=e_2\) with \(e_3\) central. The second row gives
\[
 \F(\G^*)=\{0\}\cup\{s e_1^*+q e_2^*:s\in\R,\ q\ne0\}.
\]
The coefficient \(q\) must be nonzero for a nonzero solution, since
\(\omega_\alpha=q e_1^*\wedge e_2^*\). This recovers the affine algebra
upon passage to the quotient by \(\R e_3\), as in
Corollary~\ref{c:center-pullback}.

\paragraph{Conicality and the choice of covector.}
For \(G=\operatorname{Aff}^+(\R)\times\R\), the elements
\(\exp(te_1)\) and \(\exp(ue_2)\) act on
\(s e_1^*+q e_2^*+r e_3^*\) by replacing \(q\) with \(e^{-t}q\)
and \(s\) with \(s+uq\), respectively. Hence
\[
 \Orb_{e_2^*}=\{s e_1^*+q e_2^*:s\in\R,\ q>0\},
 \qquad \Orb_{e_2^*+e_3^*}=\Orb_{e_2^*}+e_3^* .
\]
The first orbit is conical. The second lies in the affine plane
\(\beta(e_3)=1\) and hence is not conical. Translation by \(e_3^*\)
nevertheless intertwines the actions and preserves the orbit
symplectic forms, since \(e_3^*\) is fixed and annihilates all
brackets. It therefore transports the invariant primitive to the
second orbit. Pullback by the orbit map based at \(e_2^*+e_3^*\)
gives the covector \(e_2^*\) at the identity. Thus
Theorem~\ref{t:conical} concerns the covector defined by the
primitive, which can differ from the chosen base point.

\Needspace{5\baselineskip}
\section{Quadratic Lie algebras of derived length three}\label{s:quad-three}

Write \(\G^{(0)}=\G\) and
\(\G^{(j+1)}=[\G^{(j)},\G^{(j)}]\) for the derived series.
The Lie algebra \(\G\) has derived length three when
\[
 \D=\G^{(1)},\qquad I=\G^{(2)}=[\D,\D]\ne0,\qquad
 \G^{(3)}=[I,I]=0 .
\]
The metabelian quotient \(\G/I\) has abelian derived ideal
\(\D/I\). By~\eqref{eq:quad-pullback}, its Frobeniusian covectors
pull back to precisely those on \(\G\) that vanish on \(I\).
Does this smaller set suffice to decide existence? For a quadratic
Lie algebra the answer is affirmative. To determine the largest
quotient dimension, however, we may also need covectors that
do not vanish on \(I\).

\subsection{The metric identification and reduction by an abelian ideal}

A Lie algebra \(\G\) is \emph{quadratic} if it admits a nondegenerate
symmetric bilinear form \(\langle\, ,\,\rangle\) satisfying
\[
 \langle[Y,X],U\rangle=-\langle X,[Y,U]\rangle
 \qquad(X,Y,U\in\G).
\]
For connected \(G\), this condition is equivalent to bi-invariance
of the corresponding left-invariant pseudo-Riemannian metric.
Write \(X^\flat=\langle X,\cdot\rangle\) and
\(\mathfrak z=Z(\G)\). The next two results hold for any quadratic
Lie algebra, without a restriction on its derived series.

\begin{proposition}[Metric criterion]\label{p:quad-metric}
For every quadratic Lie algebra,
\[
 \G_{X^\flat}=\ker\ad_X,\qquad
 \boxed{\ \F(\G^*)=\{X^\flat:X\in[\G,X]\}\ } .
\]
Equivalently, \(X^\flat\) is Frobeniusian if and only if
\([Y,X]=X\) for some \(Y\in\G\). Every such \(X\) belongs to \(\D\)
and satisfies \(\langle X,X\rangle=0\).
\end{proposition}

\begin{proof}
Invariance gives
\[
 \omega_{X^\flat}(U,V)=\langle[X,U],V\rangle,\qquad
 b_{X^\flat}(U)=[X,U]^\flat .
\]
This proves the stabilizer formula. Since \(\ad_X\) is skew-adjoint
for a nondegenerate form, \((\ker\ad_X)^\perp=\operatorname{im}\ad_X\).
Consequently \(X^\flat\) vanishes on its stabilizer precisely when
\(X\in\operatorname{im}\ad_X=[\G,X]\). This puts \(X\) in \(\D\).
Finally \(X\in\ker\ad_X\), so \(X^\flat(X)=0\).
\end{proof}

To compare the signs in the two criteria, observe that
\((\ad_Y)^*X^\flat=-[Y,X]^\flat\). Thus \([Y,X]=X\) gives
\(X^\flat\circ\ad_{-Y}=X^\flat\) in Proposition~\ref{p:eigen}.
Geometrically, \(\Ad_{\exp(sY)}X=e^sX\). For connected \(G\),
the metric identification is equivariant, so conical coadjoint
orbits correspond exactly to conical adjoint orbits.

Invariance also gives \(\D^\perp=\mathfrak z\). If \(\D\) is
abelian, then \(\langle[\G,\D],\D\rangle=\langle\G,[\D,\D]\rangle=0\),
so \([\G,\D]\subseteq\mathfrak z\). Hence every metabelian
quadratic Lie algebra is nilpotent of class at most three
\cite[Lemma~3.3]{delBarcoOvando}. In this case \([Y,X]=X\)
forces successively \(X\in\D\), \(X\in\mathfrak z\) and \(X=0\).

\Needspace{5\baselineskip}
\begin{theorem}[Reduction by an abelian ideal]\label{t:quad-abelian}
Let \(J\) be an abelian ideal of a quadratic Lie algebra \(\G\).
Then
\begin{equation}\label{eq:quad-exists}
 \F(\G^*)\ne\{0\}
 \quad\Longleftrightarrow\quad
 \F((\G/J)^*)\ne\{0\}.
\end{equation}
\end{theorem}

\begin{proof}
Let \(q:\G\to\G/J\) be the projection. A nonzero Frobeniusian
covector on \(\G/J\) pulls back to one on \(\G\) by
Proposition~\ref{l:quotient-pullback}.

Conversely, take \(0\ne X^\flat\in\F(\G^*)\). By
Proposition~\ref{p:quad-metric}, choose \(Y\) with \([Y,X]=X\).
If \(X\notin J\), then
\([q(Y),q(X)]=q(X)\ne0\). Hence \(\ad_{q(Y)}\) has eigenvalue
\(1\), and Proposition~\ref{p:eigen} applies on \(\G/J\).
If \(X\in J\), then for every \(U\in J\),
\[
 X^\flat(U)=\langle[Y,X],U\rangle=\langle Y,[X,U]\rangle=0,
\]
since \(J\) is abelian. In this case \(X^\flat\) itself descends
to a nonzero Frobeniusian covector by~\eqref{eq:quad-pullback}.
Neither argument requires a nondegenerate metric on the quotient.
\end{proof}

\begin{corollary}[A test on the first two derived quotients]\label{c:quad-exists}
Suppose that \(\G\) is quadratic of derived length three.
Put \(\ai=\G/\D\) and \(E=\D/I\). For the action
\[
 \rho(Y+\D)(U+I)=[Y,U]+I\qquad(Y\in\G,\ U\in\D),
\]
one has \(\F(\G^*)\ne\{0\}\) if and only if some \(\rho(a)\),
\(a\in\ai\), has eigenvalue \(1\).
\end{corollary}
\begin{proof}
Changing \(Y\) by an element of \(\D\) changes \([Y,U]\)
by an element of \(I\). Changing \(U\) by an element of \(I\)
has the same effect, since \(I\) is an ideal. Thus the action
is well defined, and \(E\) is an abelian ideal in \(\G/I\)
with quotient \(\ai\). Apply
Theorem~\ref{t:quad-abelian} with \(J=I\).
By Proposition~\ref{p:extensions}, a nonzero Frobeniusian covector on
\(\G/I\) exists precisely when
\(\lambda\circ\rho(a)=\lambda\) for some \(a\in\ai\) and
\(0\ne\lambda\in E^*\). This is the stated eigenvalue condition.
\end{proof}

\subsection{Computing all covectors by restriction to the derived ideal}

We retain the hypotheses of Corollary~\ref{c:quad-exists}.
The restriction of the metric to \(\D\) has radical
\(R=\D\cap\mathfrak z\). Write
\[
 V=\D/R,\qquad p:\D\to V,\qquad \pi:\G\to\ai=\G/\D .
\]
Since \(R\) is central, \(V\) is a Lie algebra, and the induced
metric on \(V\) is nondegenerate and invariant.
Since \([V,V]=p(I)\) is abelian, \(V\) is quadratic and metabelian,
hence nilpotent of class at most three.

For \(v\in V\), choose \(X_v\in\D\) with \(p(X_v)=v\), and set
\(\lambda_v(U)=\langle X_v,U\rangle\) for \(U\in\D\).
Nondegeneracy on \(V\) identifies \(V\) with the space of
functionals in \(\D^*\) vanishing on \(R\). In particular
\(\lambda_v\) is independent of the chosen lift.
Every Frobeniusian covector is of the form \(X^\flat\) with
\(X\in\D\), and its restriction to \(\D\) equals \(\lambda_v\)
precisely when \(X\in X_v+R\). Since \(R\) is central, all such
\(X\) satisfy \([\G,X]=[\G,X_v]\). Proposition~\ref{p:quad-metric}
therefore gives
\begin{equation}\label{eq:quad-affine}
 \begin{aligned}
 \F(\G^*)&=\bigsqcup_{v\in V}\F_v,\\
 \F_v&:=\{\alpha\in\F(\G^*):\alpha|_{\D}=\lambda_v\}
       =\bigl((X_v+R)\cap[\G,X_v]\bigr)^\flat .
 \end{aligned}
\end{equation}
Here \(S^\flat=\{X^\flat:X\in S\}\). The fibers in
\eqref{eq:quad-affine} prescribe a restriction to \(\D\), whereas
those in Section~\ref{s:stabilizer-fibers} prescribe a stabilizer.

By~\eqref{eq:quad-affine}, the fiber is nonempty exactly when
\(p([Y,X_v])=v\) for some \(Y\in\G\). Replacing \(Y\) by \(Y+U\)
with \(U\in\D\) adds \([p(U),v]\) to the left-hand side. Put
\(W_v=[V,v]\). Passing to the quotient by \(W_v\) gives the
well-defined linear map
\[
 T_v:\ai\longrightarrow V/W_v,\qquad
 T_v(\pi Y)=p([Y,X_v])+W_v .
\]
Changing \(X_v\) by an element of \(R\) leaves the bracket
unchanged. Write \(L_v=\ker T_v\), \(r_v=\rank T_v\) and \(w_v=\dim W_v\).

\Needspace{5\baselineskip}
\begin{theorem}[Frobeniusian extensions of \(\lambda_v\)]\label{t:quad-fiber}
The fiber \(\F_v\) is nonempty if and only if
\begin{equation}\label{eq:quad-test}
 v+W_v\in\operatorname{im}T_v .
\end{equation}
In that case one can choose \(Y_v\in\G\) with \(p([Y_v,X_v])=v\).
Putting \(X_0=[Y_v,X_v]\), one has
\[
 \F_v=X_0^\flat+\pi^*\Ann(L_v),\qquad \dim\F_v=r_v .
\]
Every \(\alpha\in\F_v\) has the same stabilizer and quotient dimension,
\[
 \G_\alpha=\ker\ad_{X_v},\qquad
 \dim(G/H_\alpha)=\rank \omega_\alpha=w_v+2r_v .
\]
In particular, \(\F_0=\{0\}\).
\end{theorem}

\begin{proof}
Apply Proposition~\ref{p:extensions} with \(W=\D\).
For \(U\in\D\), invariance gives
\[
 S_{\lambda_v}(Y)(U)
 =\langle X_v,[Y,U]\rangle
 =-\langle p([Y,X_v]),p(U)\rangle_V .
\]
Thus \(S_{\lambda_v}(-Y_v)=\lambda_v\) is equivalent to
\(p([Y_v,X_v])=v\). As \(Y_v\) varies by an element of \(\D\),
the left side of the latter equation varies by all of \(W_v\).
Hence any solution modulo \(W_v\) can be adjusted to an exact
solution by adding an element of \(\D\). Applying this argument to the homogeneous
equation gives \(\pi(\ker S_{\lambda_v})=L_v\).

The particular extension is
\(\lambda_v\circ\ad_{-Y_v}=[Y_v,X_v]^\flat\).
Formula~\eqref{eq:extensions} now gives the affine fiber, of
dimension \(\dim\Ann(L_v)=\dim\ai-\dim L_v=r_v\).
All metric representatives differ from \(X_v\) by central elements,
so Proposition~\ref{p:quad-metric} gives the stabilizer.
Finally, \(p([\G,X_v])\) has dimension \(w_v+r_v\) and
\(p([\D,X_v])=W_v\) has dimension \(w_v\). By nondegeneracy on
\(V\), these are the ranks of \(S_{\lambda_v}\) and its restriction
to \(\D\). Formula~\eqref{eq:extension-rank} gives
\(2(w_v+r_v)-w_v=w_v+2r_v\). The zero fiber follows directly
from~\eqref{eq:quad-affine}.
\end{proof}

For \(\alpha\in\F_v\), invariance of the metric on \(V\) gives
\[
 \alpha|_I=0
 \quad\Longleftrightarrow\quad v\perp[V,V]
 \quad\Longleftrightarrow\quad v\in Z(V)
 \quad\Longleftrightarrow\quad W_v=0 .
\]
Thus, for the projection \(q:\G\to\G/I\), formula~\eqref{eq:quad-pullback}
becomes
\[
 q^*\F((\G/I)^*)=\bigsqcup_{v\in Z(V)}\F_v .
\]
If \(I\subseteq\mathfrak z\), then \(V\) is abelian and these
fibers exhaust \(\F(\G^*)\).

\Needspace{5\baselineskip}
\subsection{Two central extensions of almost abelian Lie algebras}

\begin{example}[The split diamond algebra]\label{ex:quad-diamond}
In the basis \(t,e,f,z\) consider the nonzero brackets
\[
 [t,e]=e,\qquad [t,f]=-f,\qquad [e,f]=z.
\]
The symmetric form with \(\langle t,z\rangle=\langle e,f\rangle=1\)
and all other pairings zero up to symmetry is nondegenerate and
invariant. Indeed the trilinear form
\(\langle[\,\cdot\,,\,\cdot\,],\,\cdot\,\rangle\) equals
\(t^*\wedge e^*\wedge f^*\). We have
\[
 \D=\Span\{e,f,z\},\qquad I=\R z=\mathfrak z,\qquad \G^{(3)}=0.
\]
Thus \(V=\D/\R z\) is abelian. For \(v=a\bar e+b\bar f\)
we have \(W_v=0\) and \(T_v(s\bar t)=s(a\bar e-b\bar f)\).
For \(v\ne0\) the equation \(T_v(s\bar t)=v\) is solvable
precisely when \(ab=0\). Since \(e^\flat=f^*\), \(f^\flat=e^*\)
and \(z^\flat=t^*\), we obtain
\[
 \boxed{\begin{aligned}
 \F(\G^*)=\{0\}
 &{}\cup\{s t^*+a e^*:s\in\R,\ a\ne0\}\\
 &{}\cup\{s t^*+b f^*:s\in\R,\ b\ne0\}.
 \end{aligned}}
\]
The two nonzero families have stabilizers \(\Span\{f,z\}\) and
\(\Span\{e,z\}\), respectively. Both give two-dimensional
quotients. Equivalently, the two families are the pullbacks of
the eigenline families in Proposition~\ref{p:almost} for
\(\G/\R z\), with \(D=\operatorname{diag}(1,-1)\).
\end{example}

\begin{example}[The oscillator algebra]\label{ex:quad-oscillator}
Replace the first two brackets by \([t,e]=f\) and \([t,f]=-e\),
keeping \([e,f]=z\). The invariant metric now has nonzero pairings
\(\langle t,z\rangle=\langle e,e\rangle=\langle f,f\rangle=1\)
up to symmetry. The derived series is unchanged, but the action
on \(\D/I\) is generated by a rotation. No real multiple of that
generator has eigenvalue \(1\). Hence
\(\F(\G^*)=\{0\}\) by Corollary~\ref{c:quad-exists}.
Thus the action on \(\D/I\) distinguishes the two examples
even though the dimensions of their derived ideals coincide.
\end{example}

\Needspace{5\baselineskip}
\subsection{A seven-dimensional example with nonnormal isotropy}
\label{s:quad-seven}

We now give an example in which \(I\) is not central.
The pullback from \(\G/I\) accounts for all two-dimensional
quotients, while covectors nonzero on \(I\) give four-dimensional
ones. Consider the basis \(t,e_1,e_2,h,f_1,f_2,z\) and the following
nonzero brackets, up to skew symmetry,
\begin{equation}\label{eq:quad-seven}
 \begin{aligned}
 \relax [t,e_1]&=e_1,& [t,e_2]&=-e_2,&
 [t,f_1]&=-f_1,& [t,f_2]&=f_2,\\
 [e_1,e_2]&=h,& [e_2,h]&=f_1,& [h,e_1]&=f_2,\\
 [e_1,f_1]&=z,& [e_2,f_2]&=-z .
 \end{aligned}
\end{equation}
Define a symmetric bilinear form by the nonzero pairings
\[
 \langle t,z\rangle=1,\qquad
 \langle e_i,f_j\rangle=\delta_{ij},\qquad
 \langle h,h\rangle=1 .
\]
It has signature \((4,3)\).

To see that this defines a quadratic Lie algebra, take
\(V_0=\Span\{e_1,e_2,h,\allowbreak f_1,f_2\}\) with the second row of
\eqref{eq:quad-seven} as its bracket \([\, ,\,]_0\). The vectors
\(f_1,f_2\) are central in \(V_0\) and Jacobi holds on \(e_1,e_2,h\).
The restricted metric is invariant since its bracket three-form is
\(e_1^*\wedge e_2^*\wedge h^*\). Relative to the indicated basis,
\(D=\operatorname{diag}(1,-1,0,-1,1)\) pairs opposite weights
under the metric, and weights add under brackets. Thus \(D\) is
a skew-adjoint derivation. Its one-dimensional double extension
\cite{MedinaRevoy}, with
\[
 [t,u]=Du,\qquad [u,v]=[u,v]_0+\langle Du,v\rangle z,\qquad
 [z,\G]=0\quad (u,v\in V_0),
\]
gives exactly~\eqref{eq:quad-seven} and the stated metric.

The brackets give
\[
 \D=V_0\oplus\R z,\qquad I=\Span\{h,f_1,f_2,z\},
 \qquad [I,I]=0,\qquad \mathfrak z=\R z .
\]
Thus \(I\) is abelian and \([h,e_1]=f_2\) shows that it is
not central. The quotient \(\G/I\) is almost abelian,
with operator \(\operatorname{diag}(1,-1)\).
Moreover, \(V=\D/\mathfrak z\simeq V_0\) has center
\(\Span\{f_1,f_2\}\).

\Needspace{5\baselineskip}
\begin{proposition}[Frobeniusian covectors in dimension seven]\label{p:quad-seven}
For the Lie algebra~\eqref{eq:quad-seven}, write
\[
 \begin{aligned}
 X&=x e_1+y e_2+c h+p f_1+q f_2+s z,\\
 X^\flat&=s t^*+p e_1^*+q e_2^*+c h^*+x f_1^*+y f_2^* .
 \end{aligned}
\]
Then \(\F(\G^*)\) consists of \(0\) and exactly the covectors
\(X^\flat\) in the following three families. All parameters not
constrained in the table are arbitrary real numbers.
\begin{center}
\small
\renewcommand{\arraystretch}{1.23}
\begin{tabular}{@{}clcc@{}}
\toprule
Family & Conditions & \(\dim\G_{X^\flat}\) & \(\rank \omega_{X^\flat}\)\\
\midrule
\(\mathrm{I}\) & \(x=y=c=0,\quad pq=0,\quad(p,q)\ne(0,0)\) & 5 & 2\\
\(\mathrm{II}\) & \(x\ne0,\quad y=0,\quad p=-c^2/(2x)\) & 3 & 4\\
\(\mathrm{III}\) & \(y\ne0,\quad x=0,\quad q=-c^2/(2y)\) & 3 & 4\\
\bottomrule
\end{tabular}
\end{center}
The pullback from \(\G/I\) consists of \(0\) and family
\(\mathrm{I}\).
\end{proposition}

\begin{proof}
By Proposition~\ref{p:quad-metric}, the metric representative of
a Frobeniusian covector belongs to \(\D\), so it has no
\(t\)-component.
In the equation \([Y,X]=X\), let \(a\) be the coefficient of
\(t\) in \(Y\). Comparing the \(e_1,e_2\) components and using
\(\langle X,X\rangle=0\) gives
\begin{equation}\label{eq:quad-necessary}
 ax=x,\qquad -ay=y,\qquad 2xp+2yq+c^2=0 .
\end{equation}
In particular \(xy=0\), since otherwise \(a\) would equal
both \(1\) and \(-1\).

\emph{Family \(\mathrm{I}\).}
If \(x=y=0\), then \(c=0\) by~\eqref{eq:quad-necessary}.
These three conditions say exactly that \(X^\flat\) annihilates
\(I\). Apply~\eqref{eq:quad-pullback} and Proposition~\ref{p:almost}
to the operator \(\operatorname{diag}(1,-1)\) on \(\D/I\).
The two eigenlines of its transpose give precisely family
\(\mathrm{I}\). When \(p=q=0\) the only possibility is \(s=0\).
To compare the stabilizers in the nonzero cases, observe that \(\exp(u\ad_{e_1})(p f_1)=p f_1+upz\), and similarly
\(\exp(u\ad_{e_2})(q f_2)=q f_2-uqz\). Thus the central coefficient
can be removed by an inner automorphism.

\emph{Family \(\mathrm{II}\).}
For \(x\ne0\), we must have \(a=1\), \(y=0\) and
\(p=-c^2/(2x)\). To see that there is no further condition, use
the brackets to compute
\[
 \exp(u\ad_{e_2})X
 =x e_1+(c-ux)h+
   \left(p+uc-\tfrac12u^2x\right)f_1
      +q f_2+(s-uq)z.
\]
For \(u=c/x\) the \(h\) and \(f_1\) coefficients both vanish.
Put \(s'=s-cq/x\). Applying first
\(\exp(-(q/x)\ad_h)\) and then \(\exp((s'/x)\ad_{f_1})\)
removes the \(f_2\) and \(z\) terms. The resulting vector
\(x e_1\) satisfies \([t,x e_1]=x e_1\). Since each transformation
is an automorphism, the original \(X\) also satisfies
\([Y,X]=X\) for some \(Y\).

\emph{Family \(\mathrm{III}\).}
An isometric automorphism exchanges \(e_1,e_2\) and \(f_1,f_2\)
and sends \(t,h,z\) to \(-t,-h,-z\), respectively, as one checks
in~\eqref{eq:quad-seven}. This reduces the case \(y\ne0\) to
family \(\mathrm{II}\).

All three families are now reduced, up to automorphism and
nonzero scaling, to \(f_1\) or \(e_1\). Direct computation gives
\[
 \ker\ad_{f_1}=\Span\{e_2,h,f_1,f_2,z\},\qquad
 \ker\ad_{e_1}=\Span\{e_1,f_2,z\}.
\]
These centralizers give the dimensions in the table. Equivalently,
in Theorem~\ref{t:quad-fiber}, \(r_v=1\) for both representatives,
while \(W_{f_1}=0\) and \(W_{e_1}=\Span\{h,f_2\}\) in \(V_0\).
\end{proof}

\paragraph{Nonnormal isotropy.}
For \(\alpha=e_1^\flat=f_1^*\) in family \(\mathrm{II}\), the
closed connected subgroup \(H=H_\alpha\) has Lie algebra
\(\HH=\Span\{e_1,f_2,z\}\). Since \([e_2,e_1]=-h\notin\HH\),
\(H\) is not normal. In the basis of \(\G/\HH\) represented by
\(t,e_2,h,f_1\), the only nonzero Kirillov pairings up to skew
symmetry are \(\omega_\alpha(t,f_1)=-1\) and \(\omega_\alpha(e_2,h)=1\).
Hence Proposition~\ref{p:correspondence} gives
\[
 (d\Theta_\alpha)_{eH}=t^*\wedge f_1^*-e_2^*\wedge h^*.
\]

\paragraph{Automorphism classes.}
Assume \(G\) is simply connected. The automorphisms used above
integrate to \(G\) by Lemma~\ref{l:aut-descent}, and scaling \(X\)
by a nonzero constant leaves \(\ker\ad_X\) unchanged. The two
representatives \(f_1\) and \(e_1\) correspond respectively to
\(e_1^*\) and \(f_1^*\). Proposition~\ref{p:aut-stabilizers} gives
\[
 \F(G)/\Aut(G)=
 \bigl\{[G],[H_{e_1^*}],[H_{f_1^*}]\bigr\}.
\]
Their quotient dimensions \(0,2,4\) distinguish the three classes.
Only the first two are visible on the metabelian quotient.

\Needspace{5\baselineskip}
\begin{example}[The role of the quadratic hypothesis]\label{ex:nonquad}
Let \(\mathfrak h_3=\Span\{x,y,z\}\) be the Heisenberg algebra
with \([x,y]=z\). In \(\G=\R t\ltimes\mathfrak h_3\), let
\(\ad_t\) act on \(V=\Span\{x,y\}\) by an invertible map \(D\)
of trace \(\tau\ne0\). The derivation identity gives
\([t,z]=[Dx,y]+[x,Dy]=\tau z\). Thus \(\D=\mathfrak h_3\)
and \(I=\G^{(2)}=\R z\). Since \([I,I]=0\), the derived length
is three. The algebra cannot be quadratic, since every adjoint
map of a quadratic Lie algebra is skew-adjoint and hence traceless,
whereas \(\operatorname{tr}(\ad_t)=2\tau\ne0\).

Write \(\alpha=s t^*+p x^*+q y^*+r z^*\).
\emph{Suppose first that \(r\ne0\).}
Let \(U=at+bx+cy+dz\) lie in the radical
\(\G_\alpha=\ker b_\alpha\).
Since \(0=\omega_\alpha(U,z)=a\tau r\), we have \(a=0\).
Pairing \(U\) with \(x\) and \(y\) now gives
\[
 0=\omega_\alpha(U,x)=-cr,\qquad 0=\omega_\alpha(U,y)=br.
\]
Hence \(U=dz\), and \(0=\omega_\alpha(dz,t)=-d\tau r\) forces \(d=0\).
Thus \(\G_\alpha=\{0\}\), so \(\alpha\) is Frobeniusian.

\emph{Suppose now that \(r=0\).}
Then \(\alpha\) descends to the almost abelian quotient
\(\G/I\simeq\R\bar t\ltimes_D V\).
By~\eqref{eq:quad-pullback} and Proposition~\ref{p:almost},
a nonzero \(\alpha\) is Frobeniusian precisely when
\(p x^*+q y^*\) is a nonzero real eigenvector of \(D^*\).

For \(D=\operatorname{diag}(1,2)\), this gives the two families
\(s t^*+p x^*\) with \(p\ne0\) and \(s t^*+q y^*\) with \(q\ne0\).
Their stabilizer Lie algebras are \(\Span\{y,z\}\) and
\(\Span\{x,z\}\), respectively. Every automorphism \(A\) preserves
\(I=\R z\), so \([At,Az]=\tau Az\) forces \(At\equiv t\pmod{\D}\).
The induced map on \(\D/I\) commutes with \(D\) and hence
preserves each eigenline. Thus the two stabilizers are inequivalent.
Including the point and \(G/\{e\}\) gives four classes, with
quotient dimensions \(0,2,2,4\).

For \(D=\left(\begin{smallmatrix}1&-1\\1&1\end{smallmatrix}\right)\),
the eigenvalues are \(1\pm i\), so \(D^*\) has no real eigenvector. Hence
\[
 \F((\G/I)^*)=\{0\},\qquad
 \F(\G^*)=\{0\}\cup\{\alpha\in\G^*:\alpha(z)\ne0\}.
\]
Thus, without the quadratic hypothesis, the equivalence in
Theorem~\ref{t:quad-abelian} fails for \(J=I\).
\end{example}

\Needspace{5\baselineskip}
\section{The index and dimensions of Frobeniusian quotients}
\label{s:index}

The ordinary index of a finite-dimensional real Lie algebra \(\G\)
is the minimum dimension of a coadjoint stabilizer~\cite{BurdeDekimpe},
\[
 \operatorname{ind}\G
   =\min_{\alpha\in\G^*}\dim\G_\alpha
   =\dim\G-\max_{\alpha\in\G^*}\rank \omega_\alpha .
\]
Index zero characterizes Frobenius Lie algebras~\cite{Ooms}.
To determine the largest dimension of a Frobeniusian quotient,
we restrict the minimum to covectors that vanish on their Kirillov
radicals. We call the resulting invariant the \emph{Frobeniusian index},
\[
 \operatorname{ind}_{\F}\G
   :=\min_{\alpha\in\F(\G^*)}\dim\G_\alpha .
\]
The set in the minimum is nonempty since \(0\in\F(\G^*)\).
Both indices are invariant under isomorphism by the transformation
law for Kirillov forms in Proposition~\ref{p:aut-stabilizers}.

\begin{proposition}[Maximal conical orbits]\label{p:frobeniusian-index}
Let \(G\) be a connected Lie group with Lie algebra \(\G\). Then
\[
 \begin{aligned}
 \dim\G-\operatorname{ind}\G
     &=\max_{\alpha\in\G^*}\dim\Orb_\alpha,\\
 \dim\G-\operatorname{ind}_{\F}\G
     &=\max_{\Orb_\alpha\ \mathrm{conical}}\dim\Orb_\alpha
       =\max_{H\in\F(G)}\dim(G/H).
 \end{aligned}
\]
In particular, \(\operatorname{ind}\G\le\operatorname{ind}_{\F}\G
\le\dim\G\). The two indices coincide exactly when there is
a conical orbit of maximal dimension among all coadjoint orbits.
Their difference \(\operatorname{ind}_{\F}\G-\operatorname{ind}\G\)
is even. A positive-dimensional Frobeniusian quotient exists
exactly when \(\operatorname{ind}_{\F}\G<\dim\G\).
\end{proposition}

\begin{proof}
The identity \(\dim\Orb_\alpha=\dim\G-\dim\G_\alpha\) gives the
first equality. Restricting to \(\F(\G^*)\) gives the second by
Theorem~\ref{t:conical}, including the point quotient.
The restricted maximum equals the unrestricted one precisely when
some conical orbit has maximal dimension. Both maxima are even
by skew symmetry, and the restricted maximum is positive precisely
when \(\operatorname{ind}_{\F}\G<\dim\G\).
\end{proof}

\Needspace{5\baselineskip}
\begin{corollary}[Passage to a quotient]\label{c:index-quotient}
For any ideal \(J\) of \(\G\),
\[
 \operatorname{ind}_{\F}\G
 \le \dim J+\operatorname{ind}_{\F}(\G/J).
\]
Equality holds precisely when there is an \(\alpha\in\F(\G^*)\)
with \(\alpha|_J=0\) and \(\dim\G_\alpha=\operatorname{ind}_{\F}\G\).
In particular, equality holds for every central ideal \(J\).
\end{corollary}

\begin{proof}
For the projection \(q:\G\to\G/J\), Proposition~\ref{l:quotient-pullback}
gives
\[
 \dim\G_{q^*\bar\alpha}=\dim J+\dim(\G/J)_{\bar\alpha}.
\]
By~\eqref{eq:quad-pullback}, the right-hand side of the asserted
inequality is therefore the minimum of \(\dim\G_\alpha\) over
\(\F(\G^*)\cap\Ann(J)\). Comparing with the minimum over
\(\F(\G^*)\) proves the claim. Every Frobeniusian covector
annihilates every central ideal.
\end{proof}

\subsection{Computing the Frobeniusian index}\label{s:index-computation}

For an arbitrary Lie algebra, apply Proposition~\ref{p:extensions}
with \(W=\D\). Since
\(\ker S_\lambda^*=K_\lambda\cap\D\), the condition
\(\lambda\in\operatorname{im} S_\lambda\) is equivalent to
\(\lambda|_{K_\lambda\cap\D}=0\). Hence
\[
 \operatorname{ind}_{\F}\G
 =\min_{\substack{\lambda\in\D^*\\\lambda|_{K_\lambda\cap\D}=0}}
    \dim K_\lambda .
\]

For solvable \(\G\), Theorem~\ref{t:weights} decides whether the
Frobeniusian index is strictly smaller than \(\dim\G\). In the
metabelian case, Proposition~\ref{p:extensions} gives its value
from the action on an abelian ideal \(W\supseteq\D\),
\[
 \operatorname{ind}_{\F}\G
 =\dim\G-2\max_{\substack{\lambda\in W^*\\
                 \lambda\in\operatorname{im}T_\lambda}}\rank T_\lambda .
\]
For \(\G=\R t\ltimes_D W\), this equals \(\dim\G-2\) if \(D\)
has a nonzero real eigenvalue and \(\dim\G\) otherwise.

For quadratic \(\G\) of derived length three,
Theorem~\ref{t:quad-fiber} gives
\[
 \operatorname{ind}_{\F}\G
 =\dim\G-\max_{\substack{v\in V\\ v+W_v\in\operatorname{im}T_v}}
                 (w_v+2r_v).
\]
Here \(w_v=\dim[V,v]\) and \(r_v=\rank T_v\). Restricting the
maximum to \(w_v=0\) would retain only the covectors pulled back
from \(\G/\G^{(2)}\).

\Needspace{5\baselineskip}
\begin{example}[Equal ordinary indices and different quotient dimensions]
Let \(\mathfrak b\) and \(\mathfrak o\) be the split diamond
and oscillator algebras of Examples~\ref{ex:quad-diamond}
and~\ref{ex:quad-oscillator}. Write \(\mathfrak z\) for their
respective one-dimensional centers. The two central quotients
are almost abelian with operators \(\operatorname{diag}(1,-1)\)
and \(J=\left(\begin{smallmatrix}0&-1\\1&0\end{smallmatrix}\right)\),
respectively. Both have ordinary index \(1\), since each has a Kirillov form
of rank two and an alternating form in dimension three has rank
at most two. In the original four-dimensional
algebras the ordinary index is \(2\), since the center lies in every
radical and a nonzero alternating form then has rank two.
Proposition~\ref{p:almost} and Corollary~\ref{c:index-quotient}
give the remaining entries.
\begin{center}
\renewcommand{\arraystretch}{1.18}
\begin{tabular}{@{}lccc@{}}
\toprule
Lie algebra \(\G\)&\(\operatorname{ind}\G\)&
\(\operatorname{ind}_{\F}\G\)&Maximal quotient dimension\\
\midrule
\(\mathfrak b/\mathfrak z\)&1&1&2\\
\(\mathfrak o/\mathfrak z\)&1&3&0\\
\(\mathfrak b\)&2&2&2\\
\(\mathfrak o\)&2&4&0\\
\bottomrule
\end{tabular}
\end{center}
\end{example}

\begin{example}[Strict inequality for the second derived ideal]\label{ex:quad-index}
For the seven-dimensional algebra in Proposition~\ref{p:quad-seven},
families \(\mathrm{II}\) and \(\mathrm{III}\) give
\(\operatorname{ind}_{\F}\G=3\). In fact \(\operatorname{ind}\G=3\)
as well. For a noncentral \(X\), the radical of \(\omega_{X^\flat}\)
contains \(\Span\{X,z\}\) and has odd dimension because the rank
is even. For central \(X\) the radical is all of \(\G\).

Here \(I=\G^{(2)}\) has dimension four and
\(\G/I\simeq\mathfrak b/\mathfrak z\). Hence
\[
 \operatorname{ind}_{\F}\G=3
 < 4+1=\dim I+\operatorname{ind}_{\F}(\G/I).
\]
Thus the metabelian quotient detects existence by
Theorem~\ref{t:quad-abelian}, while the maximal dimension increases
from two to four when all Frobeniusian covectors on \(\G\) are
considered.
\end{example}

\subsection{Heintze groups and the two indices}\label{s:heintze}

Let \(G\) be a Heintze group, that is, a simply connected
solvable Lie group with Lie algebra \(\G=\R t\ltimes_D\N\),
where \(\N\ne0\) is nilpotent and all eigenvalues of the
derivation \(D\) have positive real parts. These are precisely the simply connected solvable groups
of dimension at least two admitting a left-invariant Riemannian
metric of strictly negative sectional curvature
(see~\cite[Theorem~3]{Hei74} and~\cite[Corollary~7.8]{AW76}).
Since \(D\) is invertible, \(\D=\N\). The ideal \(\N\) is the
nilradical, since it has codimension one and \(\G\) is not nilpotent.

By Theorem~\ref{t:weights}, a positive-dimensional Frobeniusian
quotient exists exactly when \(D\) has a real eigenvalue,
necessarily positive.
To compute all covectors, set \(N=\exp\N\), identify \(\N^*\)
with the annihilator of \(t\) in \(\G^*\), and write
\[
 E_D=\bigcup_{c>0}\bigl(\ker(D^*-cI)\setminus\{0\}\bigr),
 \qquad \omega^\N_\lambda(u,v)=\lambda([u,v]),\qquad
 \N_\lambda=\operatorname{rad}\omega^\N_\lambda .
\]

\begin{proposition}[Covectors on a Heintze algebra]\label{p:heintze-forms}
Every nonzero conical coadjoint orbit meets \(E_D\), and
\[
 \F(\G^*)=\{0\}\cup\bigcup_{\lambda\in E_D}\Ad^*(N)\lambda .
\]
For \(\lambda\in E_D\),
\(\G_\lambda=\N_\lambda\cap\ker\lambda\) and
\(\dim(G/H_\lambda)=2+\rank \omega^\N_\lambda\).
\end{proposition}
\begin{proof}
Let \(0\ne\alpha\in\F(\G^*)\). Proposition~\ref{p:eigen} gives
\(at+u\), with \(u\in\N\), such that
\(\alpha\circ\ad_{at+u}=\alpha\). Necessarily \(a\ne0\), since
\(\ad_u\) is nilpotent. As \(\ad_{at}|_\N=aD\) is invertible,
\(at\) is regular in the sense of Azencott and Wilson.
By~\cite[Lemma~6.5]{AW76}, there is an \(n\in N\) with
\(at+u=\Ad_n(at)\). Hence \(\lambda=\Ad^*_{n^{-1}}\alpha\)
satisfies \(\lambda\circ\ad_{at}=\lambda\). Evaluating on \(t\)
and then on \(\N\) yields \(\lambda(t)=0\) and
\(D^*\lambda=a^{-1}\lambda\). Since \(a^{-1}\) is a real
eigenvalue, it is positive. Thus \(\lambda\in E_D\) and
\(\alpha=\Ad_n^*\lambda\).

Conversely, if \(\lambda\in E_D\) with \(D^*\lambda=c\lambda\),
then \(\lambda\circ\ad_{t/c}=\lambda\). The whole coadjoint orbit
of \(\lambda\) therefore lies in \(\F(\G^*)\) by
Proposition~\ref{p:eigen} and Theorem~\ref{t:conical}.

Since \(\N\) is nilpotent, \(\F(\N^*)=\{0\}\). Thus the nonzero
functional \(\lambda\) cannot vanish on \(\N_\lambda\).
Choose \(v\in\N_\lambda\) with \(\lambda(v)=1\).
For \(bt+w\in\G_\lambda\), pairing with \(v\) gives
\[
 0=\lambda([bt+w,v])=bc\lambda(v)+\omega^\N_\lambda(w,v)=bc .
\]
Thus \(b=0\). Pairing with \(\N\) and with \(t\) gives the remaining
conditions \(w\in\N_\lambda\) and
\(c\lambda(w)=0\). They are also sufficient. Since \(\ker(\lambda|_{\N_\lambda})\)
has codimension one in \(\N_\lambda\), we obtain
\(\dim(G/H_\lambda)=1+\dim\N-(\dim\N_\lambda-1)
=2+\rank\omega^\N_\lambda\).
\end{proof}

\begin{example}[Heintze algebras of derived length three]\label{ex:heintze-gap}
For \(k\ge1\), let \(\N_k\) be the direct sum of \(k\) Engel algebras,
with nonzero brackets \([X_i,Y_i]=Z_i\) and \([X_i,Z_i]=W_i\).
On the \(i\)-th summand take
\(D_i=a_i\operatorname{diag}(1,1,2,3)\), \(a_i>0\), in the
basis \(X_i,Y_i,Z_i,W_i\). The weights add in both brackets,
so \(D=\bigoplus_iD_i\) is a derivation. All its eigenvalues are
positive, and \(\G_k=\R t\ltimes_D\N_k\) is a Heintze algebra.
Since \(D\) is invertible and the summands commute,
\[
 \G_k^{(1)}=\N_k,\qquad
 \G_k^{(2)}=\bigoplus_{i=1}^k\Span\{Z_i,W_i\}\ne0,\qquad
 \G_k^{(3)}=0 .
\]
Thus every \(\G_k\) is three-step solvable, independently of \(k\)
and the \(a_i\). Its dimension is \(4k+1\).

For \(\lambda\in\N_k^*\), the Kirillov form on \(\N_k\) is
\[
 \omega^{\N_k}_\lambda=\sum_{i=1}^k X_i^*\wedge
   \bigl(\lambda(Z_i)Y_i^*+\lambda(W_i)Z_i^*\bigr).
\]
Each summand has rank at most two, and adjoining \(t\) adds at
most two to the rank. The covector \(\lambda_0=\sum_i W_i^*\)
attains the upper bound \(2k+2\) on \(\G_k\). Indeed, the pairs
\((X_i,Z_i)\) and \((t,W_1)\) give \(k+1\) nondegenerate
blocks with no cross terms. Hence \(\operatorname{ind}\G_k=2k-1\)
for every choice of the \(a_i\).

\Needspace{5\baselineskip}
To compute the Frobeniusian index for arbitrary positive \(a_i\),
put
\[
 m(c)=\#\{i:c=2a_i\ \text{or}\ c=3a_i\},\qquad
 M=\max_{c>0}m(c).
\]
If \(D^*\lambda=c\lambda\), then
\((c-2a_i)\lambda(Z_i)=(c-3a_i)\lambda(W_i)=0\).
Thus at most \(m(c)\) summands of \(\omega^{\N_k}_\lambda\)
can contribute to its rank. All of them have rank two for
\[
 \lambda_c=\sum_{2a_i=c} Z_i^*+\sum_{3a_i=c} W_i^*
 \qquad\text{when }m(c)>0 .
\]
Their ranks add because the summands are supported on distinct
Engel factors. Thus the maximum rank on \(\N_k\) for
\(\lambda\in E_D\) is \(2M\).
By Proposition~\ref{p:heintze-forms}, the largest conical orbit
has dimension \(2+2M\). Consequently,
\[
 \operatorname{ind}_{\F}\G_k=4k-1-2M,\qquad
 \boxed{\ \operatorname{ind}_{\F}\G_k-\operatorname{ind}\G_k
          =2(k-M).\ }
\]
For any integer \(1\le j\le k\), choose \(a_1=\cdots=a_j=1\) and
\(a_i=4^{i-j}\) for \(i>j\). The sets \(\{2a_i,3a_i\}\) for
\(i>j\) are pairwise disjoint and avoid \(\{2,3\}\).
Hence \(M=j\). This realizes every even difference from \(0\)
to \(2k-2\) with the same nilradical and the same ordinary
index. In particular, for \(a_i=4^{i-1}\) the largest coadjoint
orbits have dimension \(2k+2\), while the largest conical ones
have dimension four.

For \(k=1\), omit the subscripts. The covectors \(Z^*\) and \(W^*\)
give four-dimensional quotients
with isotropy algebras \(\R W\) and \(\R Y\), respectively.
Only the first is an ideal, so the quotients are inequivalent.
\end{example}

\Needspace{5\baselineskip}
\section{Upper triangular matrices and the geometry of the quotients}
\label{s:upper-triangular-quotients}

Let \(G=T_3^+(\R)\) be the group of real upper triangular \(3\times3\)
matrices with positive diagonal entries. Its Lie algebra is
\(\G=\R I_3\oplus\G_0\), where \(\G_0\) is the trace-zero algebra
of Example~\ref{ex:reductive}. The center \(\R I_3\) is contained
in every Kirillov radical, so the rank is even and at most four.
Under the identification \(\G/\R I_3\simeq\G_0\), the pullback
of the covector \(Z^*\) in that example is \(X\mapsto X_{13}\).
It is Frobeniusian by Corollary~\ref{c:center-pullback} and has
Kirillov rank four.
Hence \(\operatorname{ind}\G=\operatorname{ind}_{\F}\G=2\).
We now classify the connected isotropy subgroups.

Every \(g\in G\) has a unique factorization
\[
 g=n(u,v,w)\operatorname{diag}(a,b,c),\qquad
 n(u,v,w)=\begin{pmatrix}1&u&w\\0&1&v\\0&0&1\end{pmatrix},
 \qquad a,b,c>0.
\]
Write \(N\) for the upper unitriangular subgroup and
\(\mathfrak a\) for the diagonal Lie algebra. Set
\(x=E_{12}\), \(y=E_{23}\), and \(z=E_{13}\). The nonzero
brackets, up to skew symmetry, are
\[
 [D,x]=\chi_{12}(D)x,\quad [D,y]=\chi_{23}(D)y,\quad
 [D,z]=\chi_{13}(D)z,\quad [x,y]=z,
\]
where \(\chi_{ij}(D)=d_i-d_j\) for \(D=\operatorname{diag}(d_1,d_2,d_3)\).
In particular, \(\chi_{13}=\chi_{12}+\chi_{23}\).

\paragraph{Frobeniusian covectors.}
Write \(\alpha=\eta+p x^*+q y^*+r z^*\), with \(\eta\in\mathfrak a^*\)
and all covectors extended by zero on the other summands.
If \(r=0\), then \(\alpha\) factors through \(\G/\R z\).
The quotient is the split metabelian algebra
\(\mathfrak a\ltimes\Span\{\bar x,\bar y\}\). Applying
Propositions~\ref{l:quotient-pullback} and~\ref{p:extensions}
amounts to considering the two pairings
\(\omega_\alpha(D,x)=p\chi_{12}(D)\) and
\(\omega_\alpha(D,y)=q\chi_{23}(D)\). The weights \(\chi_{12},\chi_{23}\)
are independent. Thus the diagonal part of the radical is the
intersection of the kernels of the weights with nonzero coefficients,
and the strictly upper triangular part is spanned by \(z\) and
the inactive directions among \(x,y\). The Frobeniusian condition is
that \(\eta\) lie in the span of the active weights. This gives
\[
\begin{array}{ccl}
(p,q)&\text{Condition on }\eta&\G_\alpha\\
\hline
(0,0)&\eta=0&\G\\
p\ne0,\ q=0&\eta\in\R\chi_{12}&
       \ker\chi_{12}\oplus\Span\{y,z\}\\
p=0,\ q\ne0&\eta\in\R\chi_{23}&
       \ker\chi_{23}\oplus\Span\{x,z\}\\
p q\ne0&\eta\in\Span\{\chi_{12},\chi_{23}\}&
       \R I_3\oplus\R z\\
\end{array}
\]

Suppose next that \(r\ne0\). We reduce \(\alpha\) to a
representative with \(p=q=0\) by conjugation in \(N\).
Act first by \(\exp(sx)\). This replaces \(q\) by \(q-sr\)
and \(\eta\) by \(\eta+sp\chi_{12}\), leaving \(p,r\) unchanged.
Choose \(s=q/r\) so the new coefficient of \(y^*\) is zero.
Acting next by \(\exp(ty)\) changes \(p\) to \(p+tr\) and now
leaves the diagonal part unchanged. Taking \(t=-p/r\) gives
\[
 \eta'+r z^*,\qquad \eta'=\eta+\frac{pq}{r}\chi_{12}.
\]
The Kirillov form of this representative pairs \(x\) with \(y\)
and pairs the diagonal subalgebra with \(z\) through
\(r\chi_{13}\). Its radical is the diagonal plane
\(\ker\chi_{13}\). The representative vanishes on this plane
precisely when \(\eta'\in\R\chi_{13}\). By coadjoint invariance,
the condition on the original covector is therefore
\[
 \alpha\in\F(\G^*)\quad\Longleftrightarrow\quad
 \eta+\frac{pq}{r}\chi_{12}\in\R\chi_{13}.
\]

\Needspace{5\baselineskip}
\paragraph{Connected isotropy and automorphism classes.}

In the coordinates above, the first three rows give the proper
isotropy subgroups for \(r=0\). For \(r\ne0\) the reduced covector
has isotropy \(H_{13}\), so the original isotropy is an
\(N\)-conjugate of \(H_{13}\).
\[
\begin{array}{clc}
H&\text{Conditions}&\dim(G/H)\\
\hline
H_{12}&a=b,\ u=0&2\\
H_{23}&b=c,\ v=0&2\\
H_{12,23}&a=b=c,\ u=v=0&4\\
H_{13}&a=c,\ u=v=w=0&4\\
\end{array}
\]
The covectors \(x^*,y^*,x^*+y^*,z^*\) realize these closed
connected subgroups in order. Equivariance now gives
\[
 \boxed{\F(G)=\{G,H_{12},H_{23},H_{12,23}\}
             \cup\{nH_{13}n^{-1}:n\in N\}.}
\]
If \(J\) is the matrix reversing the order of the three basis vectors,
then \(g\mapsto J(g^{-1})^{\mathsf T}J^{-1}\) is an automorphism of
\(G\) exchanging \(H_{12}\) and \(H_{23}\). All \(N\)-conjugates of
\(H_{13}\) are equivalent under inner automorphisms.
By Proposition~\ref{p:aut-stabilizers}, the two four-dimensional
quotients are inequivalent under
automorphisms of \(G\). Indeed, the characteristic ideal
\(\D=\Span\{x,y,z\}\) meets their isotropy Lie
algebras in \(\R z\) and \(\{0\}\), respectively. Therefore
\[
 \boxed{\F(G)/\Aut(G)=\{[G],[H_{12}],[H_{12,23}],[H_{13}]\}.}
\]
Both four-dimensional quotients attain the maximal dimension
predicted by Proposition~\ref{p:frobeniusian-index}.

\paragraph{Geometry and invariant primitives.}

Put \(s=\log(a/b)\), \(t=\log(b/c)\), and \(\ell=\log(a/c)\).
The coordinates in the table below distinguish the cosets and
range freely over \(\R\). Indeed, right multiplication by
\(H_{13}\) preserves \(n\) and the ratio \(a/c\), while right
multiplication by \(H_{12,23}\) changes \(w\) freely and rescales
the diagonal by a common factor. For \(H_{12}\) the complete
invariants are \(u\) and \(a/b\).

The invariant primitives descend from the left-invariant forms
\(\alpha(g^{-1}dg)\) for \(\alpha=x^*,x^*+y^*,z^*\), respectively.
To compute them, write \(g=n\Delta\) with \(\Delta\) diagonal. The matrix
\(n^{-1}dn\) has entries \(du,dv,dw-u\,dv\) in positions
\((1,2),(2,3),(1,3)\). Conjugation by \(\Delta^{-1}\) scales these entries by
\(b/a,c/b,c/a\), respectively. The term \(\Delta^{-1}d\Delta\)
is diagonal.
Thus the quotients and their primitives are
\[
\begin{array}{lll}
\text{Quotient}&\text{Global coordinates}&\Theta\\
\hline
G/H_{12}&(u,s)&e^{-s}\,du\\
G/H_{12,23}&(u,v,s,t)&e^{-s}\,du+e^{-t}\,dv\\
G/H_{13}&(u,v,w,\ell)&e^{-\ell}(dw-u\,dv)\\
\end{array}
\]
In each case \(d\Theta\) is symplectic by
Proposition~\ref{p:correspondence}.

Writing \((u,A)\) for \(x\mapsto Ax+u\), the homomorphisms
\(g\mapsto(u,a/b)\) and \(g\mapsto((u,a/b),\allowbreak(v,b/c))\)
identify the first two quotients with \(\operatorname{Aff}^+(\R)\)
and its square. The product carries the sum of the affine primitives.

For \(H_{13}\), the form \(\vartheta=dw-u\,dv\) on \(N\) is
left invariant and contact, since \(\vartheta\wedge d\vartheta\)
is nowhere zero. With \(R=e^{-\ell}=c/a>0\), the quotient and its primitive
identify with the symplectization \((N\times\R_{>0},R\vartheta)\)
of this contact Heisenberg group.

\paragraph{The coadjoint orbit of \(z^*\).}
Since \(\Ad_\Delta^*z^*=(c/a)z^*\), the parameter \(R\) is the
scaling factor in \(\Ad_{n\Delta}^*z^*=R\,\Ad_n^*z^*\).
Direct conjugation gives
\[
 (\Ad_n^*z^*)(x)=v,\qquad (\Ad_n^*z^*)(y)=-u,\qquad
 (\Ad_n^*z^*)(z)=1 .
\]
If \(n\Delta\) fixes \(z^*\), the last equality forces \(R=1\),
and the first two give \(u=v=0\). For \(n=I_3+wz\), evaluating
\(\Ad_n^*z^*\) on a diagonal matrix \(D\) gives \(w\chi_{13}(D)\),
so \(w=0\). Conversely every diagonal matrix with \(a=c\) fixes
\(z^*\). Hence \(G_{z^*}=H_{13}\), and the covering of
Proposition~\ref{p:correspondence} is a diffeomorphism
\[
 G/H_{13}\longrightarrow\Orb_{z^*},\qquad
 (n,R)\longmapsto R\,\Ad_n^*z^* .
\]
The dilation field corresponds to \(R\partial_R\), so the formula
\(\iota_{R\partial_R}d(R\vartheta)=R\vartheta\) recovers the
invariant primitive on this four-dimensional orbit.

Finally let \(G_0\) be the determinant-one subgroup of
Example~\ref{ex:reductive}. Since \(H_{13}\) contains all positive
scalar matrices, \(G=G_0H_{13}\). Inclusion therefore identifies
\(G_0/(G_0\cap H_{13})\) with \(G/H_{13}\), and \(z^*|_{\Lie(G_0)}=Z^*\).
This gives the promised global description of the reductive
example, with its primitive, as a Heisenberg symplectization.

\Needspace{9\baselineskip}

\end{document}